\documentclass[12pt,reqno]{amsart}
\usepackage[utf8]{inputenc}

\usepackage{amsfonts, amssymb, amsmath, amsthm, mathtools, thmtools}
\usepackage{mathrsfs} 
\usepackage{latexsym}
\usepackage{enumerate}
\usepackage{multicol}
\usepackage{times}
\usepackage{verbatim}
\usepackage{tikz-cd}
\usepackage{fullpage}
\usepackage{here}
\usepackage{url}
\usepackage{csquotes}
\usepackage{placeins}
\usepackage{epic}
\usepackage{graphicx}
\usepackage{epstopdf}
\usepackage{pstricks}
\usepackage{pst-plot}
\usepackage{tikz}
\usepackage{xcolor}
\usepackage{graphicx}
\usepackage{subcaption}
\usepackage{booktabs} 

\usetikzlibrary{shapes.geometric, positioning, calc}
\newenvironment{poc}{\begin{proof}[Proof of claim]}{\end{proof}}

\input xypic
\xyoption{all}
\xyoption{poly}
\DeclarePairedDelimiter{\abs}{\lvert}{\rvert}

\usepackage[colorlinks=true]{hyperref}
\hypersetup{citecolor=blue, linkcolor=blue}
\usepackage[capitalise]{cleveref}

\crefname{equation}{}{}
\crefname{figure}{{\sc Figure}}{{\sc Figure}}
\crefname{subsection}{Subsection}{Subsections}

\usetikzlibrary{matrix,arrows,decorations.pathmorphing}

\usepackage[euler]{textgreek}
\usepackage{tikz,tikz-cd}
\usepackage[colorinlistoftodos, textwidth = 2.3cm]{todonotes}
\newcommand{\nc}{\newcommand}

\newtheorem{theorem}{Theorem}[section]
\newtheorem{proposition}[theorem]{Proposition}
\newtheorem{lemma}[theorem]{Lemma}
\newtheorem{corollary}[theorem]{Corollary}
\newtheorem{conjecture}[theorem]{Conjecture}
\newtheorem{claim}[theorem]{Claim}

\newtheorem*{claim*}{Claim}

\newtheorem{problem}[theorem]{Problem}

\theoremstyle{definition}

\newtheorem{definition}[theorem]{Definition}

\newcommand{\Z}{{\mathbb Z}}

\newcommand{\ex}{\mathrm{ex}}

\usepackage{tabstackengine}
\stackMath

\numberwithin{equation}{section} 
\numberwithin{figure}{section}
\numberwithin{table}{section}

\nc{\Beaver}[1]{\todo[size=\tiny,color=cyan!10]{#1 \\ \hfill --- Beaver}}
\nc{\BEAVER}[1]{\todo[size=\tiny,inline,color=cyan!10]{#1
		\\ \hfill --- Beaver}}
  
\nc{\Semin}[1]{\todo[size=\tiny,color=magenta!10]{#1 \\ \hfill --- Semin}}
\nc{\SEMIN}[1]{\todo[size=\tiny,inline,color=magenta!10]{#1
		\\ \hfill --- Semin}}

\nc{\nt}[1]{\todo[size=\tiny,color=exgreen!10]{#1 \\ \hfill --- Note}}
\nc{\NT}[1]{\todo[size=\tiny,inline,color=exgreen!10]{#1
		\\ \hfill --- Note}}

\title{Product representations of perfect $d$-th powers}

\author{Jihyo Chae}
\address{Department of Mathematics\\ Yonsei University\\ 50 Yonsei-ro Seodaemun-gu, Seoul 03721\\ South Korea}
\email{jihyochae@yonsei.ac.kr}
\author{Chi Hoi Yip}
\address{Department of Mathematics, Hong Kong University of Science and Technology, Clear Water Bay, Hong Kong}
\email{machyip@ust.hk}
\author{Semin Yoo}
\address{Discrete Mathematics Group \\ Institute for Basic Science \\ 55 Expo-ro Yuseong-gu, Daejeon 34126 \\ South Korea}
\email{syoo19@ibs.re.kr}
\subjclass[2020]{11B30, 05D05}
\keywords{perfect power, product representation, prime number}

\begin{document}

\begin{abstract}
Let $F_{k,d}(n)$ denote the maximum size of a subset of $\{1,\ldots,n\}$ containing no $k$ distinct elements whose product is a perfect $d$-th power.
The asymptotic behavior of $F_{k,d}(n)$ remains largely open when $d\nmid k$, even for $d=2$, while asymptotics in the case $d\mid k$ were previously known for $d\in\{2,3\}$.
In this paper, we determine the asymptotic behavior of $F_{dm,d}(n)$ for all $d\ge2$ and $m\ge1$, resolving a question of Fleiner--Juh\'asz--K\"ov\'er--Pach--S\'andor and a corrected version of a conjecture of Verstra\"ete.
We prove that $F_{d,d}(n)/n$ converges to a positive constant and that, for $m\ge2$,
\[
    F_{dm,d}(n)=(C_{d,m}+o(1))\frac{n(\log\log n)^{\lceil\log_m d\rceil-1}}{\log n}
\]
for some constant $C_{d,m}>0$.
Moreover, for $m\ge d$, we establish the stronger formula
\[
    F_{dm,d}(n)=\sum_{j=1}^s\pi(n/c_j)+O_{d,m}\left(\frac{n^{1-1/(2d)}}{(\log n)^{2-1/d}}\right)
\]
for a unique set of positive integers $c_1<\cdots<c_s$.
We also establish lower bounds for the remainder and determine the denominators explicitly for $2\le d\le5$.
\end{abstract}

\maketitle

\section{Introduction}

For a positive integer $n$, write $[n]:=\{1,2,\ldots,n\}$, and let $\pi(x)$ denote the number of primes at most $x$.

The classical multiplication table problem of Erd\H{o}s \cite{E55} asks for the number of distinct entries in the $n\times n$ multiplication table $(ij)_{1\le i,j\le n}$, or equivalently, the number of distinct products $ab$ with $a,b\in[n]$. Ford \cite[Corollary~3]{Ford08} determined the order of magnitude of this quantity.

A closely related extremal problem, also studied by Erd\H{o}s \cite{E38}, asks how large a subset $A\subseteq[n]$ can be if all the products $ab$ with $a,b\in A$ and $a<b$ are distinct. In terms of the multiplication table, we retain only the rows and columns corresponding to the elements of $A$ and require that all entries strictly above the main diagonal of the resulting table be distinct. This is the multiplicative Sidon problem for pairs of distinct elements.
More generally, following Pach \cite{Pach}, for an integer $m\ge2$, we call a set $A$ of positive integers a \emph{multiplicative $m$-Sidon set} if the equation
\[
    a_1\cdots a_m=b_1\cdots b_m
\]
has no solution consisting of $2m$ distinct elements of $A$.

Observe that any such solution gives rise to $2m$ distinct elements whose product is a perfect square, since $a_1\cdots a_m b_1\cdots b_m=(a_1\cdots a_m)^2$.
The converse, however, need not hold, even when $m=2$.
For instance, the six pairwise products of the elements of $\{2,3,5,30\}$ are distinct, whereas $2\cdot3\cdot5\cdot30=30^2$.

This observation leads to an extremal problem studied by Erd\H{o}s, S\'ark\"ozy, and S\'os \cite{ESS95}, which serves as the starting point for our work.
For each integer $k\ge2$, let $F_k(n)$ denote the maximum size of a set $A\subseteq[n]$ containing no $k$ distinct elements whose product is a perfect square.
In particular, when $k=2m$ with $m\ge2$, every such set is necessarily a multiplicative $m$-Sidon set.
Erd\H{o}s, S\'ark\"ozy, and S\'os \cite{ESS95} studied $F_k(n)$ and proved that $F_2(n)=\left(6/\pi^2+o(1)\right)n$ and, for every fixed integer $\ell\ge1$, $F_{4\ell}(n)=\pi(n)+o(\pi(n))$ and $F_{4\ell+2}(n)=\pi(n)+\pi(n/2)+o(\pi(n))$.
Thus the leading asymptotics are known for every even $k$. There have been several refined estimates on $F_k(n)$ for even $k\geq 4$; see, for example, Gy\H{o}ri \cite{Gyori95}, Naor--Verstra\"{e}te \cite{NV08}, Pach \cite{P15, P19}, and Pach--Vizer \cite{PV23}. 

As a generalization of $F_k(n)$, for fixed integers $k\ge1$ and $d\ge2$, one can define $F_{k,d}(n)$ as the maximum size of a set $A\subseteq[n]$ containing no solution to
\[
    a_1\cdots a_k=x^d, \qquad a_1<\cdots<a_k,
\]
with $a_1,\ldots,a_k\in A$ and $x\in\mathbb Z$.
Let $\Gamma_{k,d}$ denote the family of sets of positive integers containing no such solution. Thus
\[
    F_{k,d}(n)=\max\{|A|:A\subseteq[n],\ A\in\Gamma_{k,d}\},
\]
and $F_{k,2}(n)=F_k(n)$.
Fleiner, Juh\'asz, K\"ov\'er, Pach, and S\'andor \cite{FJKPS} investigated the case $d=3$, obtaining asymptotic formulas and bounds for various values of $k$.
More recently, Yang and Zhao \cite{YZ26} determined the asymptotic behavior of $n-F_{2,d}(n)$ for every fixed $d\ge3$, resolving some questions raised in \cite{FJKPS}.

Granville and Soundararajan \cite{GS01} studied a variant of this problem. They provided an asymptotic formula for the maximum size of a subset $A$ of $\{1,2,\ldots, N\}$ such that $A$ does not contain an odd number of distinct elements whose product is a perfect square. Very recently, Pach and S\'andor \cite{PS26} studied a related variant in which one requires that the product of every nonempty subset of the given set is not a perfect $d$-th power.

More generally, Verstra\"ete \cite{V06} studied product representations of polynomials. For $h\in\Z[X]$ and positive integers $k,n$, let $F_k(n;h)$ be the maximum size of a set $A\subseteq[n]$ containing no $k$ distinct elements whose product is $h(x)$ for some $x\in\Z$.
In particular, $F_k(n;X^d)=F_{k,d}(n)$.
He formulated the following conjecture:

\begin{conjecture}[{\cite[Conjecture 3]{V06}}]\label{conj:V}
Let $h \in \Z[X]$ and let $k$ be a positive integer. 
Then, for some positive constant $\rho=\rho(k,h)$ depending only on $k$ and $h$, either $F_k(n;h)/n \to \rho$ or $F_k(n;h)/\pi(n) \to \rho$ as $n \to \infty$.
\end{conjecture}

In this paper, we focus on the classical setting $h(x)=x^d$.
When $d\nmid k$, it has long been known that $F_{k,d}(n)$ is of linear order in $n$; see \cite{V06}. However, the precise asymptotic behavior in this regime remains largely open and some partial progress has been made toward \cref{conj:V}. 
For instance, when $d=2$ and $k\ge5$ is odd, Erd\H{o}s, S\'ark\"ozy, and S\'os proved that $F_{k,2}(n)\gg n$, while Tao \cite{T25} recently showed that $F_{k,2}(n)\le (1-c_k+o(1))n$ for some $c_k>0$; the existence of the limiting density is still unknown. 
More generally, recent work of Fleiner, Juh\'asz, K\"ov\'er, Pach, and S\'andor \cite{FJKPS} gives improved density bounds for $F_{k,d}(n)$ when $d\nmid k$, and proves $F_{d+1,d}(n)=(1+o(1))n$.

The main goal of this paper is to determine the asymptotic behavior of $F_{k,d}(n)$ when $d\mid k$. 
In particular, we completely settle \cref{conj:V} in this regime: the conjecture holds when $k=d$ and when $k\ge d^2$, whereas it fails for every $d<k<d^2$ with $d\mid k$.
Our results improve several results of \cite{V06} and \cite{FJKPS}.

Finally we discuss $F_{k,d}(n)$ with $d\mid k$ and $d<k<d^2$. In this case we show \cref{conj:V} is false. Previously $F_{6,3}(n)=(1+o(1))\frac{n\log \log n}{\log n}$ \cite{FJKPS}.

\begin{problem}[{\cite[Problem 37]{FJKPS}}]
Is it true that for any $d\ge4$ and $k>d$, $d \mid k$, there exist constants $c_{k,d}>0$ and $C_{k,d} \in \mathbb Z^+$ such that
\[F_{k,d}(n)=(c_{k,d}+o(1))\pi_{C_{k,d}}(n)?\]
\end{problem}

We completely resolve this problem.

\begin{theorem}\label{cor:subcritical-hierarchy}
Let $d\ge2$ and $m\ge2$ be fixed integers. Then there exists a positive constant $C_{d,m}$ such that
\[
 F_{dm,d}(n)=(C_{d,m}+o(1))\frac{n(\log\log n)^{\lceil\log_m d\rceil-1}}{\log n}.
\]
Moreover, with $r=\lceil\log_m d\rceil$ and $b=\lfloor(m-1)/\lfloor m^r/d\rfloor\rfloor$, we have $1\le (r-1)!C_{d,m}\le\sum_{j=1}^b1/j$.
\end{theorem}
The asymptotic of $F_{6,3}(n)$ was determined in \cite{FJKPS}, where the authors crucially used a result of Erd\H{o}s \cite{E64b} on multiplicative representation of integers.

We establish the following stronger theorem when $m\ge d$. Following \cite{V06}, let $J(m,d)$ be the smallest integer $J$ such that there is a partition of $m$ into parts of size at least $d$ and at most $J$.

\begin{theorem}\label{conj:2}
Let $m \ge d \ge2$ be integers. Then there exist a unique positive integer $d-1\leq s \le J(m,d)-1$ and unique integers $c_1<c_2<\ldots<c_s$ with $c_j=j$ for $1\leq j\leq d-1$ such that
\[
    F_{dm,d}(n) = \sum_{i=1}^{s}\pi(n/c_i)+O_{d,m}\left(\frac{n^{1-\frac{1}{2d}}}{(\log n)^{2-\frac{1}{d}}}\right).
\]
Moreover, if $d\ge3$, then, with $\theta_{d,m}:=\frac{(d-1)m}{dm-1}$, we have
\[
    F_{dm,d}(n)-\sum_{i=1}^s\pi(n/c_i)\gg_{d,m}\frac{n^{\theta_{d,m}}}{(\log n)^{2\theta_{d,m}-1}}.
\]
If $m<d^2-d+1$, then
\[
    F_{dm,d}(n)-\sum_{i=1}^s\pi(n/c_i)\gg_{d,m}\frac{n^{3/4}}{(\log n)^{3/2}}.
\]
\end{theorem}

Weaker versions of the asymptotic formula for the cases $d=2$ and $d=3$ follow from the results of \cite{ESS95} and \cite{FJKPS}, respectively. When $d=2$, we refer to \cite{ESS95,PV23} for quantitative lower bounds for the remainder.

Combining \cref{conj:2} with the lower bound of Fleiner et al.~\cite[Theorem~16]{FJKPS}, we obtain
\[
    F_{9,3}(n)-\pi(n)-\pi(n/2)\asymp\frac{n^{5/6}}{(\log n)^{5/3}},
\]
which determines the correct order of magnitude of the remainder.

\cref{conj:2} is structural: it gives a unique finite prime sum with $s\le J-1$ terms and a power-saving error term, but does not, in general, determine its denominators explicitly. In contrast, \cref{cor:J-1} gives a representation with exactly $J-1$ terms at the expense of a weaker error term.
A second goal of the paper is therefore to identify these denominators in concrete cases and to obtain quantitative error terms. We carry this out completely when $d=4,5$ as well as give streamlined proofs (with improved error terms) for the known cases $d=2,3$.

Finally we discuss $F_{d,d}(n)$. It is straightforward to show that $F_{2,2}(n)$ equals the number of square-free numbers up to $n$ and in particular $F_{2,2}(n)=\frac{6}{\pi^2}(n)+O(\sqrt{n})$; see for example \cite{ESS95}. It was proved in \cite{FJKPS} that $F_{3,3}(n)=(C_3+o(1))n$ for some constant $0.69<C_3<0.73$. Our next theorem extends their result to general $d$ with a quantitative error term.

\begin{theorem}\label{thm:Fdd-density}
Let $d\ge2$ be fixed. Then there exists a constant $C_d>0$ such that
\[
    F_{d,d}(n)=C_dn+O\big(n\exp(-c\sqrt{\log n\log \log n})\big)
\]
for some constant $c>0$. 
\end{theorem}

The proofs in the three regimes share a common strategy. We decompose integers into a coefficient and a part supported on large primes, and reduce the original extremal problem to finite combinatorial optimization problems involving the coefficients. These problems are formulated in terms of multisets of exponent vectors when $m=1$, admissible families of coefficient sets when $m\geq d$, and multidimensional admissible arrays when $2\leq m<d$. In each case, suitable number-theoretic estimates allow us to obtain matching upper and lower bounds and establish the convergence of the corresponding extremal constants.

\subsection*{Notations}
Throughout, $p$ always denotes a prime, and $\sum_p$ and $\prod_p$ represent sums and products over all primes. We use the Vinogradov notation $\ll$; we write $X \ll Y$ or $Y\gg X$ if there is an absolute constant $C>0$ so that $|X| \leq CY$.

For each positive integer $n$, let $\ell(n)$ be the largest prime factor of $n$. For a prime $p$ and a positive integer $n$, let $v_p(n)$ denote the exponent of $p$ in the prime factorization of $n$. 
For each positive integer $n$, write $[n]:=\{1,2,\ldots,n\}$.

\section{Proof of \cref{thm:Fdd-density}}

In this section, we prove \cref{thm:Fdd-density}, which extends \cite[Theorem~8]{FJKPS} from $d=3$ to arbitrary $d\ge 3$. We generalize and refine their approach.

We first recall the following standard estimate on counting the number of $y$-rough numbers up to $x$:
\[\Phi(x,y)= \#\left\{a\le x:\gcd\left(a,\prod_{p\le y}p\right)=1\right\},
\]
which follows from the fundamental lemma of sieve theory (see \cite[Theorem~19.1]{Koukoulopoulos}).

\begin{lemma}\label{lem:rough-numbers}
Let $x,y\ge2$ satisfy $\log x\le y\le\sqrt{x}$, and set $u=\log x/\log y$. Then, uniformly in $x$ and $y$,
\[
    \Phi(x,y)=x\prod_{p\le y}\left(1-\frac1p\right)\left(1+O\left(e^{-cu\log u}\right)\right),
\]
where $c>0$ and the implied constant are absolute.
\end{lemma}
We also write $\Phi^*(x,y)$ for the number of squarefree $y$-rough numbers up to $x$.

Fix an integer $d\ge2$. We first introduce some notations. Let $p_j$ denote the $j$th prime. Throughout this section, we assume that $r$ is a positive integer with $p_r\ge d-1$.
We identify each element $\alpha=(\alpha_1,\ldots,\alpha_r)\in\mathbb Z_d^r$ with its representative satisfying $0\le\alpha_j\le d-1$. For every positive integer $r,i$ and $\alpha\in \Z_d^r$, define
\[
    w_{r,i}(\alpha):=\#\left\{b\in\mathbb N:\prod_{j=1}^r p_j^{\alpha_j} b^d\le i\right\}=\left\lfloor \left(\frac{i}{\prod_{j=1}^r p_j^{\alpha_j}}\right)^{1/d}\right\rfloor.
\]

Let $\mathcal S_{r,i}$ be the collection of multisets of elements of $\mathbb Z_d^r$ in which each vector $\alpha$ occurs at most $w_{r,i}(\alpha)$ times and no submultiset of cardinality $d$ has sum $\mathbf 0$ in $\mathbb Z_d^r$.
Define
\[
    S_r(i):=\max\{|M|:M\in\mathcal S_{r,i}\}.
\]
Since $d\alpha=\mathbf0$ for every $\alpha\in\mathbb Z_d^r$, every member $M$ in $\mathcal S_{r,i}$ has multiplicity at most $d-1$ at each $\alpha$. Set
\[
    H_r:=(d-1)^d\prod_{j=1}^r p_j^{d-1}.
\]
If $i\ge H_r$, then $w_{r,i}(\alpha)\ge d-1$ for every $\alpha$.
Since the condition on sums already forces each vector to occur at most $d-1$ times, we have, for $i\ge H_r$,
\begin{equation}\label{eq:Fdd-saturation}
    S_r(i)=S_r(H_r).
\end{equation}

Observe that $S_r(i)$ is precisely the maximum cardinality of a set of $p_r$-smooth integers in $[i]$ belonging to $\Gamma_{d,d}$. Indeed, each such set gives rise to a multiset in $\mathcal S_{r,i}$ by taking exponent vectors modulo $d$. Conversely, if a vector $\alpha$ occurs with multiplicity $m_\alpha$ in a multiset in $\mathcal S_{r,i}$, we may represent its occurrences by the distinct integers
\[
    p_1^{\alpha_1}\cdots p_r^{\alpha_r}b^d,\qquad 1\le b\le m_\alpha.
\]
These integers are at most $i$ by the definition of $w_{r,i}(\alpha)$ and are $p_r$-smooth since $m_\alpha\le d-1\le p_r$. Distinct vectors give distinct integers, and the zero-sum condition ensures that the resulting set belongs to $\Gamma_{d,d}$. Setting $S_r(0)=0$, we see that $S_r(i)-S_r(i-1)\in\{0,1\}$, and it can equal $1$ only if $i$ is $p_r$-smooth. Thus, defining
\[
    \mathcal D_r:=\{i\ge1:S_r(i)>S_r(i-1)\},
\]
we have $S_r(i)=|\mathcal D_r\cap[i]|$ for every $i\ge1$, and every element of $\mathcal D_r$ is $p_r$-smooth. By \eqref{eq:Fdd-saturation}, we also have $\mathcal D_r\subseteq[H_r]$.

Given $r$ as above, which may depend on $n$, each $a \in [n]$ admits a unique decomposition into its $p_r$-smooth part and its $p_r$-rough part. Formally, we write each $a \in [n]$ as 
    \[
    a= p_1^{e_1} \cdots p_r^{e_r} a',
    \]
with $a'$ being a $p_r$-rough number. 

First, we prove an upper bound on $F_{d,d}(n)$.
\begin{claim}\label{clm:Fdd-upper}
For all positive integers $n$ and $r$ with $p_r\ge d-1$, we have $F_{d,d}(n)\le U(n,r)$, where
\[
    U(n,r):=\sum_{i\in\mathcal D_r}\Phi(n/i,p_r).
\]
\end{claim}
\begin{poc}
Let $A\subseteq[n]$ with $A\in\Gamma_{d,d}$.
For each $p_r$-rough integer $t\le n$, let $A_t$ be the set of elements of $A$ whose $p_r$-rough part is $t$. Since $A_t\in\Gamma_{d,d}$, the set $\{a/t:a\in A_t\}$ also belongs to $\Gamma_{d,d}$; moreover, every element of this set is $p_r$-smooth
and is at most $n/t$. Thus, 
\[
    |A_t|\le S_r(\lfloor n/t\rfloor)=\#\{i\in\mathcal D_r:i\le n/t\}.
\]
Since the sets $A_t$ partition $A$, it follows that
\begin{align*}
    |A|&=\sum_{\substack{1\le t\le n\\ t\text{ is }p_r\text{-rough}}}|A_t|\le \sum_{\substack{t\le n\\t\text{ is }p_r\text{-rough}}}\#\{i\in\mathcal D_r:i\le n/t\}\\
    &=\sum_{i\in\mathcal D_r}\#\{t\le n/i:t\text{ is }p_r\text{-rough}\}=\sum_{i\in\mathcal D_r}\Phi(n/i,p_r).
\end{align*}
Taking the maximum over $A$ proves the claim.
\end{poc}

Next we give a lower bound on $F_{d,d}(n)$.
\begin{claim}\label{clm:Fdd-lower}
For all positive integers $n$ and $r$ with $p_r\ge d-1$, we have $F_{d,d}(n)\ge L(n,r)$, where
\[
    L(n,r):=\sum_{i\in\mathcal D_r}\Phi^*(n/i,p_r).
\]
\end{claim}
\begin{poc}
Let $X$ be the collection of $p_r$-rough, squarefree positive integers.
For each $1\le i\le n$, choose a set $T_i$ of $p_r$-smooth integers in $[i]$ belonging to $\Gamma_{d,d}$ with $|T_i|=S_r(i)$. Set
\[
    A:=\bigcup_{u\in X\cap[n]}uT_{\lfloor n/u\rfloor}.
\]
By construction, $A\subseteq[n]$. By the uniqueness of the decomposition into smooth and rough parts and the same counting argument as in the preceding proof, we have
\[
    |A|=\sum_{u\in X\cap[n]}S_r(\lfloor n/u\rfloor)=\sum_{i\in\mathcal D_r}\Phi^*(n/i,p_r)=L(n,r).
\]

We prove that $A\in \Gamma_{d,d}$. Assume that $a_1, \dots, a_d$ are distinct elements in $A$ such that $a_1 \cdots a_d=x^d$ is a perfect $d$th power. For each $j \in [d]$, write $a_j = a_j'u_j$, with $a_j'$ being the $p_r$-smooth part and $u_j$ being the $p_r$-rough part of $a_j$. Since $u_j$ is squarefree for $1\leq j \leq d$, every prime factor $p>p_r$ dividing $x^d$ divides each $u_j$. Thus, $u_1=u_2=\cdots=u_d$, and $a_1'a_2'\dots a_d'$ is also a $d$-th power. Let $i=\lfloor n/u_1\rfloor$. Then $a_1',\ldots,a_d'$ are distinct elements of $T_i$ whose product is a perfect $d$th power, contradicting $T_i\in\Gamma_{d,d}$. Therefore $A\in\Gamma_{d,d}$, proving the claim.
\end{poc}

Set $E(n,r)=U(n,r)-L(n,r)$. Since every element of $\mathcal D_r$ is $p_r$-smooth, each integer of the form $it$, with $i\in\mathcal D_r$ and $t$ being $p_r$-rough, has a unique such representation; moreover, if $t$ is not squarefree, then $it$ is divisible by $p^2$ for some prime $p>p_r$. Consequently,
\begin{align}
    E(n,r)&=\sum_{i\in\mathcal D_r}\big(\Phi(n/i,p_r)-\Phi^*(n/i,p_r)\big)\notag\\
    &\le\#\{a\le n:p^2\mid a \text{ for some prime }p>p_r\}\le n\sum_{p>p_r}\frac{1}{p^2}\ll\frac{n}{p_r}. \label{eq:Enr}
\end{align}
This estimate is uniform in $n$ and $r$.

Define
\begin{equation}\label{eq:Fdd-Gamma-alternative}
    \Gamma_r:=\prod_{j=1}^r\left(1-\frac1{p_j}\right) \cdot \sum_{i\in\mathcal D_r}\frac1i.
\end{equation}
Since every element of $\mathcal D_r$ is $p_r$-smooth, we have
\[
    \Gamma_r\le\prod_{j=1}^r\left(1-\frac1{p_j}\right) \cdot \sum_{\substack{i\ge1\\ i\text{ is }p_r\text{-smooth}}}\frac1i=1.
\]

\begin{claim}\label{clm:Fdd-main}
The limit $\lim_{n\to \infty }F_{d,d}(n)/n$ exists. Moreover, denoting the limit by $C_d$, we have $\Gamma_r=C_d+O(1/p_r)$.
\end{claim}
\begin{poc}
    From Claims~\ref{clm:Fdd-upper} and \ref{clm:Fdd-lower}, 
    \begin{equation}\label{eq:Fdd-sandwich}
        L(n,r) \le F_{d,d}(n) \le U(n,r)
    \end{equation} 
holds for each fixed $r$ as above. By inclusion-exclusion, the definition of $U(n,r)$, and the finiteness of $\mathcal D_r$, we have
    \[
        \lim_{n\to\infty}\frac{U(n,r)}n=\Gamma_r.
    \]
    Combining this with \eqref{eq:Enr} and \eqref{eq:Fdd-sandwich}, we obtain
    \[
        \Gamma_r-O(1/p_r)\le\liminf_{n\to\infty}\frac{F_{d,d}(n)}n \le\limsup_{n\to\infty}\frac{F_{d,d}(n)}n\le\Gamma_r.
    \]
    Letting $r\to\infty$, we conclude that the limit $C_d:=\lim_{n\to\infty}F_{d,d}(n)/n$ exists and $\Gamma_r=C_d+O(1/p_r)$.
    Moreover, the set of squarefree positive integers belongs to $\Gamma_{d,d}$, since the product of $d$ squarefree integers can be a perfect $d$th power only if these integers are identical. Thus $C_d\ge6/\pi^2>0$.
\end{poc}
\begin{claim}
We have
\[
    F_{d,d}(n)=C_dn+O\big(n\exp(-c\sqrt{\log n \log \log n})\big)
\]    
for some constant $c>0$.
\end{claim}
\begin{poc}
    Put $T=\sqrt{\log n\log\log n}$ and, by Bertrand's postulate, choose $r$ such that $e^T\le p_r\le 2e^T$. Write $y=p_r$ and $V_r=\prod_{j=1}^r(1-1/p_j)$.
    Throughout the proof, $c>0$ denotes an absolute constant that may vary from line to line. By Claim~\ref{clm:Fdd-upper},
    \[
        U(n,r)=\sum_{\substack{i\in\mathcal D_r\\ i\le\sqrt n}}\Phi(n/i,y)+\sum_{\substack{i\in\mathcal D_r\\ i>\sqrt n}}\Phi(n/i,y).
    \]
    To estimate the first sum, note that uniformly for $i\le\sqrt n$, we have $\log(n/i)\le y\le\sqrt{n/i}$ for sufficiently large $n$, and
    \[
        u:=\frac{\log(n/i)}{\log y}\asymp\sqrt{\frac{\log n}{\log\log n}}, \qquad u\log u\asymp T.
    \]
    Thus, by \cref{lem:rough-numbers} and the fact that $V_r\sum_{i\in\mathcal D_r}1/i=\Gamma_r\le1$, we have
    \begin{align*}
        \sum_{\substack{i\in\mathcal D_r\\ i\le\sqrt n}}\Phi(n/i,y)=nV_r\sum_{\substack{i\in\mathcal D_r\\ i\le\sqrt n}}\frac1i+O(ne^{-cT}).
    \end{align*}
    To estimate the second sum, put $\sigma=1-T/(4\log n)$.
Since every element of $\mathcal D_r$ is $y$-smooth and $\Phi(n/i,y)\le n/i$, Rankin's trick gives
\begin{align*}
    \sum_{\substack{i\in\mathcal D_r\\ i>\sqrt n}}\Phi(n/i,y)\le n\sum_{\substack{i>\sqrt n\\
        i\text{ is }y\text{-smooth}}}\frac1i \le n^{(1+\sigma)/2} \sum_{\substack{i\ge1\\ i\text{ is }y\text{-smooth}}} \frac1{i^\sigma}=n^{(1+\sigma)/2}\prod_{p\le y}(1-p^{-\sigma})^{-1}.
\end{align*}
Moreover, since $\sigma\ge1/2$ for sufficiently large $n$, Mertens' estimate gives
\[
    \log\prod_{p\le y}(1-p^{-\sigma})^{-1}\ll\sum_{p\le y}p^{-\sigma}\le y^{1-\sigma}\sum_{p\le y}\frac1p \ll(\log n)^{1/4}\log\log y=o(T),
\]
where we used $y\le2e^T$.
Combining these estimates with $n^{(1+\sigma)/2}=n\exp(-T/8)$, we obtain
\begin{equation}\label{eq:Fdd-smooth-tail}
  n\sum_{\substack{i>\sqrt n\\ i\text{ is }y\text{-smooth}}}\frac1i \ll ne^{-cT}.
\end{equation}
    Combining the above estimates and using~\eqref{eq:Fdd-smooth-tail} to extend the main term to all $i\in\mathcal D_r$, we obtain
\[
    U(n,r)=nV_r\sum_{i\in\mathcal D_r}\frac1i+O(ne^{-cT})=\Gamma_r n+O(ne^{-cT}).
\]
    Finally, by \eqref{eq:Enr}, \eqref{eq:Fdd-sandwich}, and Claim~\ref{clm:Fdd-main}, we obtain
    \[
        F_{d,d}(n)=U(n,r)+O(n/p_r)=C_dn+O(ne^{-cT}),
    \]
    as required.
\end{poc}

\section{Preliminaries} 

\subsection{Extremal graph theory}
We first recall an extremal bound for bipartite graphs.
The following lemma is well-known; see for example \cite[Theorem 2.2]{AKS03} and \cite[Lemma 11]{V06}.

\begin{lemma}\label{lem:dregular}
Let $s\geq d\geq2$. Let $G=(X,Y;E)$ be a bipartite graph which does not contain a bipartite $d$-regular subgraph with $s$ vertices in each part. Then
\[
|E|\le s\,|X|\,|Y|^{1-\frac{1}{d}}+(s-1)|Y|.
\]    
\end{lemma}

Next we use Lemma~\ref{lem:dregular} to deduce a useful corollary. Roughly speaking, if $B\in \Gamma_{dm,d}$ can be covered by a product set $XY$, then we can use $|X|$ and $|Y|$ to bound $|B|$.

\begin{corollary}\label{cor:edges}
Let $d\geq 2$ and $m\geq d$ be positive integers. Let $B\in \Gamma_{dm,d}$ and $J=J(m,d)$. Let $X,Y$ be subsets of positive integers such that $B \subset XY=\{xy:x\in X, y\in Y\}$. Then
\[|B|\leq J|X||Y|^{1-\frac{1}{d}}+(J-1)|Y|+dm.\]
\end{corollary}
\begin{proof}
Consider a bipartite graph $G=(X,Y;E)$. Its edge set $E$ is built as follows: for each $b\in B$, we find some factorization $b=xy$ such that $x\in X$ and $y\in Y$, and we draw an edge between $x$ and $y$. 
Thus, we have $|E|=|B|$.

Let $(k_1,k_2,\dots,k_t)$ be a partition of $m$ such that $d\leq \min \{k_j:1\leq j\leq t\}\leq \max\{k_j:1\le j\le t\}=J$. For the sake of contradiction, suppose otherwise that
\begin{equation}\label{eq:assumption}
|E|> J|X||Y|^{1-\frac{1}{d}}+(J-1)|Y|+d(k_1+k_2+\cdots+k_t).   
\end{equation}
Let $G_1:=G$. We recursively construct edge-disjoint subgraphs $H_1,H_2,\dots,H_t$ such that, for each $1\le i\le t$, the graph $H_i$ is a bipartite $d$-regular subgraph with $k_i$ vertices in each part.

Suppose that for some $1\le i\le t$, the graphs $H_1,\dots,H_{i-1}$ have already been chosen. Let $G_i$ be the graph obtained from $G$ by deleting the edges of $H_1,\dots,H_{i-1}$. For $1 \le j \le i-1$, since each $H_j$ is $d$-regular with $k_j$ vertices in each part, we have $|E(H_j)|=dk_j$.
Thus,
\[
|E(G_i)|\ge |E|-d(k_1+\cdots+k_{i-1}).
\]
Combining this with inequality~\eqref{eq:assumption}, we have
\[
|E(G_i)| > J|X||Y|^{1-\frac{1}{d}}+(J-1)|Y|+d(k_i+\cdots+k_t).
\]
In particular, since $J=\max\{k_1,\dots,k_t\}$, we have $J\ge k_i$, and so
\[
J|X||Y|^{1-\frac{1}{d}}+(J-1)|Y| \ge k_i|X||Y|^{1-\frac{1}{d}}+(k_i-1)|Y|.
\]
It follows that
\[
|E(G_i)| > k_i|X||Y|^{1-\frac{1}{d}}+(k_i-1)|Y|.
\]
Thus, by Lemma~\ref{lem:dregular}, the graph $G_i$ contains a bipartite $d$-regular subgraph $H_i$ with $k_i$ vertices in each part. 

Now consider the graph $H$ built by taking the edge disjoint union $H_1\cup H_2\cup\cdots\cup H_t$. Since the union is edge-disjoint, we have $|E(H)|=\sum_{i=1}^t |E(H_i)| =\sum_{i=1}^t dk_i =dm$.
Moreover, for every vertex $v$ of $H$, the degree $\deg_H(v)$ is a multiple of $d$, since $\deg_H(v)=\sum_{i=1}^t \deg_{H_i}(v)$, and each summand is either $0$ or $d$.

Now consider the $dm$ distinct elements of $B$ corresponding to the edges of $H$. Their product is
\[
\prod_{xy\in E(H)} xy=\prod_{x\in X} x^{\deg_H(x)}\prod_{y\in Y} y^{\deg_H(y)}.
\]
Since every exponent on the right-hand side is divisible by $d$, this product is a $d$th power. This contradicts the assumption that $B\in\Gamma_{dm,d}$.
\end{proof}

Given $m \ge d \ge 2$, define $\mathcal{H}_{d,m}$ as the collection of all nonempty bipartite graphs with at most $dm$ edges such that each vertex $v$ satisfies $\deg(v) >0$ and $d \mid \deg(v)$, up to isomorphism.

We begin with the following simple observation.

\begin{lemma}\label{lem:C4-free}
Let $m\ge d\ge2$ with $m<d^2-d+1$. Then every $C_4$-free bipartite graph is $\mathcal H_{d,m}$-free.
\end{lemma}
\begin{proof}
Suppose that a $C_4$-free bipartite graph contains a subgraph $H\in\mathcal H_{d,m}$ with vertex classes $X$ and $Y$.
Since $\delta(H)\ge d$ and $e(H)\le dm$, we have $|X|,|Y|\le m$.
Fix a vertex $x\in X$ and choose $d$ of its neighbors. Each of these neighbors has at least $d-1$ neighbors other than $x$, and these sets of neighbors are pairwise disjoint since $H$ is $C_4$-free. Thus $|X|\ge 1+d(d-1)>m,$ a contradiction.
\end{proof}

Next we use probabilistic method to construct large $\mathcal{H}_{d,m}$-free bipartite graphs. 
\begin{lemma}\label{lem:remainder-graphs}
    Let $2 \le d \le m$. For all positive integers $u$, $v$, there exists an $\mathcal{H}_{d,m}$-free bipartite graph $G= (A, B; E)$ with $\abs{A}= u$, $\abs{B} = v$, and $\abs{E}\gg_{d,m} (uv)^{\theta_{d,m}}$, where $\theta_{d,m}=\frac{(d-1)m}{dm-1}$.
\end{lemma}

\begin{proof}
    Set $\theta=\theta_{d,m}$. Consider a random bipartite graph $G'= (A, B ; E')$ with $\abs{A}=u$, $\abs{B}=v$ with each edge across $A$ and $B$ is included in $E'$ independently with probability $p=\eta(uv)^{\theta-1}$, where $\eta \in (0,1)$ is a constant to be chosen later.

    For each $H = (V_1, V_2; E(H)) \in \mathcal{H}_{d,m}$, define $X_H$ as the number of copies of $H$ in $G'$. Observe that $\abs{V_i}\le e(H)/d$ holds for $i\in \{1,2\}$, as each vertex in $H$ has degree at least $d$. From our definition of $G'$,
    \[
    \mathbb{E}[X_H] \ll_{d,m} (uv)^{e(H)/d}p^{e(H)} = \eta^{e(H)}(uv)^{e(H)(1/d-1+\theta)}.
    \]
    As $e(H) \le dm$, we have $e(H)(1/d-1+\theta)\le m-dm+dm\theta= \theta$. Also, since $H$ is bipartite and each vertices of $H$ has degree at least $d$, we have $e(H)\ge d^2$. It follows that $\mathbb{E}[X_H]\ll_{d,m} \eta^{d^2}(uv)^{\theta}$ for each $H \in \mathcal{H}_{d,m}$. 
    
    Define $X_{\mathcal{H}}$ as $\sum_{H \in \mathcal{H}_{d,m}}X_H$. Note that the family $\mathcal{H}_{d,m}$ is finite, since its members have at most $dm$ edges and no isolated vertices. Thus $\abs{\mathcal{H}_{d,m}}$ is a constant depending only on the choice of $d$ and $m$, and this gives
    \[
    \mathbb{E}[X_\mathcal{H}] \ll_{d,m} \eta^{d^2}(uv)^{\theta}.
    \]
Choosing $\eta$ sufficiently small, we obtain
\[
    \mathbb E[e(G')-X_\mathcal{H}]\ge\frac{\eta}{2}(uv)^\theta.
\]
Thus there exists a realization of $G'$ for which $e(G')-X_\mathcal{H}\ge\frac{\eta}{2}(uv)^\theta$. Deleting one edge from each forbidden copy gives an $\mathcal H_{d,m}$-free graph with $\gg_{d,m}(uv)^\theta$ edges, as required.
\end{proof}

We next apply the probabilistic construction in \cref{lem:remainder-graphs} to graphs whose vertices are labeled by primes. 

\begin{lemma}\label{lem:prime-labelled-remainder}
Fix integers $m\ge d\ge2$ and $T\ge1$, and let $\theta=\theta_{d,m}$ be as given in \cref{lem:remainder-graphs}. For all sufficiently large $n$, there is an $\mathcal H_{d,m}$-free bipartite graph $G$ whose vertices are labeled
by distinct primes in $(T,n^\theta]$, with $pq\le n$ for every edge $\{p,q\}\in E(G)$, and
\[
    e(G)\gg_{d,m}\frac{n^\theta}{(\log n)^{2\theta-1}}.
\]
\end{lemma}
\begin{proof}
Observe that $1/2<\theta<1$. Set $L=\lfloor(\theta-1/2)\log_2 n\rfloor$.
For $1\le i\le L$, let
\[
    P_i=(2^{i-1}\sqrt n,2^i\sqrt n]\cap\mathbb P,\qquad Q_i=(2^{-i-1}\sqrt n,2^{-i}\sqrt n]\cap\mathbb P.
\]
These $2L$ sets are pairwise disjoint and consist of primes in $(T,n^\theta]$ for sufficiently large $n$. Moreover, $pq\le n$ for every $p\in P_i$ and $q\in Q_i$. By the prime number theorem, uniformly for $1\le i\le L$,
\[
    |P_i||Q_i|\asymp_{d,m}\frac{n}{(\log n)^2}.
\]
By \cref{lem:remainder-graphs}, there exists an $\mathcal H_{d,m}$-free bipartite graph $G_i$ with parts $P_i,Q_i$
and $\gg_{d,m}n^\theta/(\log n)^{2\theta}$ edges.
Let $G$ be their disjoint union. Then $G$ is still $\mathcal H_{d,m}$-free. Since $L\asymp_{d,m}\log n$, we have
\[
    e(G)\gg_{d,m}\frac{n^\theta}{(\log n)^{2\theta-1}}.\qedhere
\]
\end{proof}

Finally, we note a lemma on extremal numbers of complete partite hypergraphs due to Erd\H os \cite[Corollary of Theorem 1]{E64-2}. 
We write $K^{(R)}_{m,\ldots,m}$ for the complete $R$-partite, $R$-uniform hypergraph with $m$ vertices in each of its $R$ vertex classes.
Its edges are all $R$-element sets obtained by choosing one vertex from each class.

\begin{lemma}\label{lem:unbalanced-complete-box}
    Let $R,m\ge2$ be fixed integers.
    Let $H$ be an $R$-partite, $R$-uniform hypergraph with vertex classes $V_1,\ldots,V_R$, containing no copy of $K^{(R)}_{m,\ldots,m}$.
    Let $N_1,\ldots,N_R$ be positive integers satisfying $|V_i|\le N_i$, and put
    \[
        L:=\min_{1\le i\le R}N_i.
    \]
    Then for sufficiently large $L$,
    \[
        e(H)\le (3R)^R \left(\prod_{i=1}^R N_i\right)L^{-1/m^{R-1}}.
    \]
\end{lemma}

\subsection{Prime numbers}
We collect the number-theoretic tools used in our counting arguments.
First, the following lemma is due to Erd\H os \cite[Lemma 1]{E68}.
\begin{lemma}\label{lem:factorization}
Every positive integer $\leq n$ can be written as $uv$ with $v\leq u$, such that either $u$ is a prime or $u\leq n^{2/3}$.    
\end{lemma}

We also recall the following classical theorem of Mertens.
\begin{lemma}\label{lem:Mertens}
As $n\to \infty$, we have
\[
\prod_{p<n}\left(1-\frac{1}{p}\right)=(1+o(1))\frac{e^{-\gamma}}{\log n},
\]
where $\gamma$ is the Euler--Mascheroni constant.   
\end{lemma}

\begin{lemma}\label{lem:finite-sequence}
Let $P$ and $Q$ be two distinct finite sets of positive integers with size at most $J$. Then there exist a nonnegative integer $r\leq 2J-1$ and a nonzero constant $C_0$ such that
\[
    \sum_{c\in P}\pi(n/c)-\sum_{c\in Q}\pi(n/c)=(C_0+o(1))\frac{n}{(\log n)^{r+1}}.
\]
\end{lemma}

\begin{proof}
We first show that there exists an integer $0\leq r\leq 2J-1$ such that
\begin{equation}\label{eq:nonequal}
    \sum_{c\in P}\frac{(\log c)^r}{c}\ne\sum_{c\in Q}\frac{(\log c)^r}{c}.
\end{equation}
Write $P\triangle Q=\{a_1,\ldots,a_\ell\}$, where $a_1<\cdots<a_\ell$, and note that $1\leq\ell\leq 2J$.
For each $1\leq i\leq\ell$, put
\[
    \varepsilon_i=
    \begin{cases}
        1,&a_i\in P\setminus Q,\\
        -1,&a_i\in Q\setminus P.
    \end{cases}
\]
If \eqref{eq:nonequal} fails for every $0\leq r\leq\ell-1$,
then
\[
    \sum_{i=1}^{\ell}\frac{\varepsilon_i}{a_i}(\log a_i)^r=0 \qquad \text{for every }0\leq r\leq\ell-1.
\]
Since the numbers $\log a_1,\ldots,\log a_\ell$ are distinct, the Vandermonde matrix $((\log a_i)^r)_{0\leq r\leq\ell-1,\,1\leq i\leq\ell}$ is nonsingular. Thus $\varepsilon_i/a_i=0$ for every $i$, a contradiction.

Let $r$ be the smallest nonnegative integer for which \eqref{eq:nonequal} holds. Recall the classical asymptotic expansion of the prime-counting function
\[
    \pi(x)=x\sum_{j=0}^{r}\frac{j!}{(\log x)^{j+1}}+O_r\left(\frac{x}{(\log x)^{r+2}}\right).
\]
Put $L=\log n$. For each fixed positive integer $c$ and $0\leq j\leq r$, the binomial expansion gives
\begin{align*}
    \frac{1}{(\log(n/c))^{j+1}}=\frac{1}{L^{j+1}}\left(1-\frac{\log c}{L}\right)^{-j-1}=\sum_{h=0}^{r-j}\binom{j+h}{h}\frac{(\log c)^h}{L^{j+h+1}} +O_{c,r}\left(\frac{1}{L^{r+2}}\right).
\end{align*}
Substituting this expansion into the formula for $\pi(n/c)$ and grouping the resulting terms by $u=j+h$, we obtain
\begin{align*}
    \pi(n/c)&=\frac{n}{c}\sum_{j=0}^{r}\sum_{h=0}^{r-j}j!\binom{j+h}{h}\frac{(\log c)^h}{L^{j+h+1}}+O_{c,r}\left(\frac{n}{L^{r+2}}\right)\\
    &=\frac{n}{c}\sum_{u=0}^{r}\frac{u!}{L^{u+1}}\sum_{h=0}^{u}\frac{(\log c)^h}{h!}+O_{c,r}\left(\frac{n}{L^{r+2}}\right).
\end{align*}

By the minimality of $r$, we have
\[
    \sum_{c\in P}\frac{(\log c)^h}{c}=\sum_{c\in Q}\frac{(\log c)^h}{c} \qquad \text{for }0\leq h<r.
\]
Thus, when we sum the expansion over $c\in P$ and subtract the corresponding sum over $c\in Q$, all terms with $h<r$ cancel. It follows that
\begin{align*}
    &\sum_{c\in P}\pi(n/c)-\sum_{c\in Q}\pi(n/c)\\
    &\qquad=\left(\sum_{c\in P}\frac{(\log c)^r}{c}-\sum_{c\in Q}\frac{(\log c)^r}{c}
    \right)\frac{n}{(\log n)^{r+1}}+O_{P,Q,r}\left(\frac{n}{(\log n)^{r+2}}\right).
\end{align*}
Taking $C_0$ to be the expression in parentheses proves the lemma, since $C_0\ne0$ by the choice of $r$.
\end{proof}
\subsection{Sums of unit fractions}
\begin{lemma}\label{lem:finite-representations}
Let $J\ge2$ be an integer and let $\alpha>0$. There are only finitely many tuples $(c_1,\ldots,c_s)$ of positive integers with $1\le s\le J-1$ and $c_1<\cdots<c_s$ such that
\[
    \sum_{j=1}^s\frac1{c_j}=\alpha.
\]
\end{lemma}

\begin{proof}
We prove by induction on $s$ that, for every $\alpha>0$, there are only finitely many such tuples of length $s$.
When $s=1$, the equation $1/c_1=\alpha$ determines $c_1$ uniquely if a solution exists.

Now let $s\ge2$ and assume the assertion holds for tuples of length $s-1$. Fix $\alpha>0$. In any solution of length $s$, the ordering $c_1<\cdots<c_s$ gives
\[
    \alpha=\sum_{j=1}^s\frac1{c_j}\le\frac{s}{c_1}.
\]
Thus $c_1\le s/\alpha$, so there are only finitely many possibilities for $c_1$.

For each $c_1$ occurring in a solution, the remaining denominators satisfy
\[
    \sum_{j=2}^s\frac1{c_j}=\alpha-\frac1{c_1}>0.
\]
Once $c_1$ is fixed, the right-hand side is fixed. By the induction hypothesis, there are only finitely many possibilities for $(c_2,\ldots,c_s)$. This proves the assertion for length $s$.

Finally, there are only finitely many possible lengths $1\le s\le J-1$, so the conclusion follows.
\end{proof}

\begin{lemma}\label{lem:gap-sums}
Let $J\ge2$ be an integer and let $\alpha>0$.
There exists $\delta=\delta(\alpha,J)>0$ such that, for every $1\le s\le J-1$ and all positive integers $c_1<\cdots<c_s$, if we have $\sum_{j=1}^s1/c_j<\alpha $, then
\[\sum_{j=1}^s\frac1{c_j}\le\alpha-\delta.
\]
\end{lemma}

\begin{proof}
Suppose, for a contradiction, that no such $\delta$ exists.
Then, for every $n\ge1$, there are an integer $1\le s_n\le J-1$ and positive integers $c_{1,n}<\cdots<c_{s_n,n}$ such that
\[
    \alpha-\frac1n<\sum_{j=1}^{s_n}\frac1{c_{j,n}}<\alpha.
\]
Since $s_n$ takes only finitely many values, we may pass to a subsequence on which $s_n=s$ is constant. Along this subsequence, the reciprocal sums converge to $\alpha$ from below.

For all sufficiently large $n$, we have
\[
    \frac{\alpha}{2}<\sum_{j=1}^s\frac1{c_{j,n}}\le\frac{s}{c_{1,n}},
\]
where the last inequality follows from $c_{j,n}\ge c_{1,n}$ for every $j$. Thus $c_{1,n}<2s/\alpha$. Since $c_{1,n}$ is a positive integer, we may pass to a further subsequence on which $c_{1,n}$ is constant.

Now consider the remaining denominators in order. If $c_{j,n}$ is bounded along the current subsequence, we may pass to a further subsequence on which it is constant. If $c_{j,n}$ is unbounded, we may instead pass to a subsequence on which $c_{j,n}\to\infty$.
In the latter case, $c_{i,n}\to\infty$ for every $i\ge j$, since $c_{i,n}\ge c_{j,n}$.

Thus, after passing to a subsequence, there are some $1\le r\le s$ and fixed integers $c_1<\cdots<c_r$ such that $c_{j,n}=c_j$ for $1\le j\le r$ and $c_{j,n}\to\infty$ for $r<j\le s$.
Taking the limit of the reciprocal sums gives
\[
    \alpha=\lim_{n\to\infty}\sum_{j=1}^s\frac1{c_{j,n}}=\sum_{j=1}^r\frac1{c_j}.
\]
But the first $r$ denominators are fixed throughout this subsequence. Thus, for every $n$ in the subsequence,
\[
    \sum_{j=1}^s\frac1{c_{j,n}} \ge \sum_{j=1}^r\frac1{c_j} =\alpha,
\]
contradicting the strict upper bound with which we started.
\end{proof}

A standard application of Brun's sieve gives the following lemma, see for example \cite[Lemma 3]{E68} and \cite[Chapter 19]{Koukoulopoulos}:
\begin{lemma}\label{lem: sieve}
Let $\mathcal P$ be any set of primes at most $x$.
Then, uniformly in $x\ge2$ and $\mathcal P$,
\[
    \#\left\{1 \le a\le x:\gcd\left(a,\prod_{p \in \mathcal P}p\right)=1\right\} \ll x\prod_{p\in\mathcal P}\left(1-\frac1p\right),
\]
where the implied constant is absolute.
\end{lemma}

\section{Counting elements with small largest prime factors in sets from $\Gamma_{dm,d}$}

Let $m\geq d \ge2$, and put $J=J(m,d)$.
For a set $A\subseteq[n]$ belonging to $\Gamma_{dm,d}$, we establish an upper bound, uniform in the positive integer $M$, for the number of elements $a\in A$ satisfying $\ell(a)\le n/M$.
This estimate will be used to control the contribution of these elements to the main asymptotic formula.
Our proof is inspired by \cite{E68} and \cite{V06}. 

\begin{proposition}\label{prop:upperbound}
Let $d\geq 2$ and $m\geq d$ be positive integers. Let $M$ be a positive integer. Let $A\subseteq [n]$ and $A\in \Gamma_{dm,d}$.
Then, uniformly in $M$,
\[
     \#\left\{ a \in A : \ell(a) \leq \frac{n}{M} \right\}\leq(J-1)\pi\left(\frac{n}{M}\right)+O_{d,m}\left(\frac{n^{1-\frac{1}{2d}}}{(\log n)^{2-\frac{1}{d}}}\right).
\]
\end{proposition}

\begin{proof}
We prove the following four claims.

\begin{claim}
Uniformly in $M$, we have
\[
     \#\left\{ a \in A : n^{2/3}\leq \ell(a) \leq \frac{n}{M} \right\}\leq(J-1)\pi\left(\frac{n}{M}\right)+O_{d,m}\left(n^{1-\frac{2}{3d}}\right).
\]
\end{claim}

\begin{poc}
If $M>n^{1/3}$, then the interval $\left[n^{2/3},n/M\right]$ is empty, and there is nothing to prove. Thus we may assume $M\le n^{1/3}$.

Set
\[
    t_M:=\left\lfloor \log_2\left(\frac{n^{1/3}}{M}\right)\right\rfloor .
\]
For $0\le i\le t_M$, let 
\[
X_i=\{1,2,\dots,M2^{i+1}\} \qquad \text{and} \qquad Y_i=\left\{p\ \text{prime}:\frac{n}{M2^{i+1}}<p\le \frac{n}{M2^i}\right\}.
\]
For $0\le i\le t_M$, if $\ell(a)\in Y_i$, then $a/\ell(a)\in X_i$. Moreover, by the choice of $t_M$, the intervals $Y_i$, $0\le i\le t_M$, cover all primes in $\left[n^{2/3},n/M\right]$.
It follows that
\[
\left\{ a \in A : n^{2/3}\leq \ell(a) \leq \frac{n}{M} \right\}\subseteq \bigcup_{i=0}^{t_M} X_iY_i.
\]
Thus, by Corollary~\ref{cor:edges}, we have
\begin{align*}
\#\left\{ a \in A : n^{2/3}\leq \ell(a) \leq \frac{n}{M} \right\}&\le \sum_{i=0}^{t_M}\left(J|X_i||Y_i|^{1-\frac{1}{d}}+(J-1)|Y_i|+md\right) \\
&\le\sum_{i=0}^{t_M}JM2^{i+1}\left(\frac{n}{M2^i}\right)^{1-\frac{1}{d}}+\sum_{i=0}^{t_M}(J-1)|Y_i|+dm(t_M+1)\\
&\le J M^{\frac{1}{d}}n^{1-\frac{1}{d}}\sum_{i=0}^{t_M}2^{1+\frac{i}{d}}+(J-1)\pi\left(\frac{n}{M}\right)+O_{d,m}(\log n).
\end{align*}
Since $2^{t_M}\le n^{1/3}/M$, we have
\[
    \sum_{i=0}^{t_M}2^{i/d}\ll_d\left(\frac{n^{1/3}}{M}\right)^{1/d}.
\]
Therefore
\[
    M^{\frac1d}n^{1-\frac1d}\sum_{i=0}^{t_M}2^{i/d}\ll_d n^{1-\frac1d}M^{\frac1d}\left(\frac{n^{1/3}}{M}\right)^{1/d}=n^{1-\frac{2}{3d}}.
\]
This proves the claim.
\end{poc}

Let $A'=\{a\in A:\ell(a)<n^{2/3}\}$.
Next we estimate the size of $A'$.

By Lemma~\ref{lem:factorization}, for each $a\in A'$, we can write $a=u_av_a$ with $v_a\leq u_a$, such that either $u_a$ is a prime or $u_a\leq n^{2/3}$. Note that we always have $u_a\leq n^{2/3}$, since $\ell(a)<n^{2/3}$. We choose such a factorization with $v_a$ minimized.

\begin{claim}
We have
\[
     \#\left\{ a \in A' : v_a\leq n^{1/3} \right\}=O_{d,m}\left(n^{1-\frac{2}{3d}}\right).
\]
\end{claim}

\begin{poc}
By the definition of $v_a$, we have
\[
\left\{ a \in A' : v_a\leq n^{1/3} \right\}\subseteq \{v:v\leq n^{1/3}\}\cdot \{u:u\leq n^{2/3}\}.
\]
Thus, Corollary~\ref{cor:edges} implies that
\[
\#\left\{ a \in A' : v_a\leq n^{1/3} \right\}\leq J n^{1/3}(n^{2/3})^{1-\frac1d}+(J-1)n^{2/3}+dm=O_{d,m}\left(n^{1-\frac{2}{3d}}\right).\qedhere
\]
\end{poc}

Next, we bound the number of $a\in A'$ such that $v_a\in [n^{1/3},n^{1/2}]$. Set $L=\lceil 1000d\log\log n\rceil$.

\begin{claim}
We have
\[
     \#\left\{ a \in A' : n^{1/3}< v_a\leq n^{1/2}/2^L \right\} = O_{d,m}\left(\frac{n^{1-\frac{1}{2d}}}{(\log n)^{10}}\right).
\]
\end{claim}

\begin{poc}
Set $t=\left\lceil \frac16\log_2 n\right\rceil$.
For $0\le i\le t$, let
\[
X_i=\left[\frac{n^{1/2}}{2^{L+i+1}},\frac{n^{1/2}}{2^{L+i}}\right]\cap\mathbb Z \qquad \text{and} \qquad Y_i=\left[1,2^{L+i+1}n^{1/2}\right]\cap\mathbb Z.
\]
For $0\le i\le t$, if $v_a\in X_i$, then $a/v_a\in Y_i$. Thus
\[
\left\{ a \in A' : n^{1/3}\leq v_a\leq n^{1/2}/2^L \right\}\subseteq \bigcup_{i=0}^{t}X_iY_i.
\]
Thus, by Corollary~\ref{cor:edges}, we have
\begin{align*}
&\#\left\{ a \in A' : n^{1/3}\leq v_a\leq n^{1/2}/2^L \right\}\\
&\leq \sum_{i=0}^{t} \left(J|X_i||Y_i|^{1-\frac1d}+(J-1)|Y_i|+dm\right)\\
&\leq \sum_{i=0}^{t} J\frac{n^{1/2}}{2^{i+L}} \left(2^{i+L+1}n^{1/2}\right)^{1-\frac1d} + \sum_{i=0}^{t}(J-1)2^{i+L+1}n^{1/2} + dm(t+1)\\
&\ll_{d,m} n^{1-\frac1{2d}} \sum_{i=0}^{\infty}\frac{1}{(2^{i+L})^{1/d}} + n^{2/3}(\log n)^{O(1)}\\
&\ll_{d,m} \frac{n^{1-\frac1{2d}}}{(\log n)^{10}} + n^{2/3}(\log n)^{O(1)}.
\end{align*}
Here we used
\[
2^{-L/d}\leq (\log n)^{-1000\log 2} \ll (\log n)^{-10}.
\]
Since $d\ge 2$, the term $n^{2/3}(\log n)^{O(1)}$ is $O_{d,m}(n^{1-\frac1{2d}}/(\log n)^{10})$. This proves the claim.
\end{poc}

\begin{claim}
We have
\[
     \#\left\{ a \in A' : n^{1/2}/2^L<v_a\leq n^{1/2}\right\} = O_{d,m}\left(\frac{n^{1-\frac{1}{2d}}}{(\log n)^{2-\frac1d}}\right).
\]
\end{claim}

\begin{poc}
For $0\le i\le L-1$, let
\[
X_i=\left\{v\in\mathbb Z:\frac{n^{1/2}}{2^{i+1}}<v\leq \frac{n^{1/2}}{2^i}, \text{ and }v\text{ has no prime factor }<n^{1/7}\right\},
\]
and
\[
Y_i=\left\{u\in\mathbb Z:1\leq u\leq 2^{i+1}n^{1/2}, \text{ and }u\text{ has no prime factor in }(2^{2i+2},n^{1/6})\right\}.
\]

Let $a\in A'$ such that $n^{1/2}/2^L<v_a\leq n^{1/2}$.
Then there exists a unique $0\le i\le L-1$ such that $n^{1/2}/2^{i+1}<v_a\leq n^{1/2}/2^i$,
and it follows that $u_a=a/v_a\leq 2^{i+1}n^{1/2}$.
We show that $v_a\in X_i$ and $u_a\in Y_i$.

First, suppose that $v_a\notin X_i$, so $v_a$ has a prime factor $p<n^{1/7}$. Set $\widetilde u_a=pu_a$ and $\widetilde v_a=v_a/p$.
Then $a=\widetilde u_a\widetilde v_a$ with $\widetilde v_a<v_a\leq u_a<\widetilde u_a$ and $\widetilde u_a=pu_a<n^{1/7}2^Ln^{1/2}<n^{2/3}$ for sufficiently large $n$, contradicting the minimality of $v_a$.

Next, suppose that $u_a\notin Y_i$, so $u_a$ has a prime factor $p\in(2^{2i+2},n^{1/6})$.
Set $\widetilde u_a=pv_a$ and $\widetilde v_a=u_a/p$.
Then $a=\widetilde u_a\widetilde v_a$ with
\[
    \widetilde v_a = \frac{u_a}p < \frac{2^{i+1}n^{1/2}}p < \frac{n^{1/2}}{2^{i+1}}<v_a \qquad \text{and} \qquad \widetilde u_a=pv_a<n^{1/6}n^{1/2}=n^{2/3},
\]
again contradicting the minimality of $v_a$.

Therefore
\[
\left\{a \in A' : n^{1/2}/2^L<v_a\leq n^{1/2}\right\} \subseteq \bigcup_{i=0}^{L-1}X_iY_i.
\]
For each $0\leq i\leq L-1$, Lemmas~\ref{lem:Mertens} and~\ref{lem: sieve} imply that
\[
|X_i|\ll \frac{n^{1/2}}{2^i} \prod_{p < n^{1/7}}\left(1-\frac1p\right)\ll \frac{n^{1/2}}{2^i\log n},
\]
and
\[
|Y_i|\ll 2^{i+1}n^{1/2}\prod_{2^{2i+2}<p < n^{1/6}}\left(1-\frac1p\right)\ll\frac{(i+1)2^in^{1/2}}{\log n}.
\]
Thus, by Corollary~\ref{cor:edges}, we have
\begin{align*}
&\#\left\{ a \in A' : n^{1/2}/2^L<v_a\leq n^{1/2} \right\}\\
&\le\sum_{i=0}^{L-1}\left(J|X_i||Y_i|^{1-\frac1d}+(J-1)|Y_i|+dm\right)\\
&\ll_{d,m}\sum_{i=0}^{\infty}\frac{n^{1/2}}{2^i\log n}\left(\frac{(i+1)2^in^{1/2}}{\log n}\right)^{1-\frac1d}+\sum_{i=0}^{L-1}
\frac{(i+1)2^in^{1/2}}{\log n}+dmL\\
&\ll_{d,m}\frac{n^{1-\frac1{2d}}}{(\log n)^{2-\frac1d}}\sum_{i=0}^{\infty}\frac{((i+1)2^i)^{1-\frac1d}}{2^i}+n^{1/2}(\log n)^{O(1)}\\
&\ll_{d,m}\frac{n^{1-\frac1{2d}}}{(\log n)^{2-\frac1d}},
\end{align*}
as required.
\end{poc}

Combining the four claims, we get
\[
\#\left\{a\in A:\ell(a)\leq \frac nM\right\}\le(J-1)\pi\left(\frac nM\right)+O_{d,m}\left(\frac{n^{1-\frac1{2d}}}{(\log n)^{2-\frac1d}}\right),
\]
uniformly in $M$. This proves the proposition.
\end{proof}

\section{Proof of \cref{conj:2}}\label{sec:5}

In this section, we prove \cref{conj:2}.
Let $d\ge 2$ and let $m\ge d$, and put $J:=J(m,d)$. 
Recall that $J\le 2d-1$.

\subsection{Setup}
For $t\ge 1$, write
\[
    I_t(n):=\left(\frac{n}{t+1},\frac{n}{t}\right].
\]
For a set $A\subseteq [n]$ and a prime $p>\sqrt n$, define the \emph{coefficient set} as
\[
    C_A(p):=\{c\in\mathbb N: cp\in A\}.
\]
If $p\in I_t(n)$, then $C_A(p)\subset [t]$.

\begin{definition}\label{def:admissible}
Let $d,m\ge 2$. A finite family $\mathcal F$ of finite subsets of $\mathbb N$ is called \textit{$(d,m)$-admissible} (or simply \textit{admissible}) if there do not exist $B_1,\ldots,B_m\in\mathcal F$ (repetitions allowed) and $d$-element subsets $S_i\subseteq B_i$ for $1\le i\le m$ such that
\[
    \prod_{i=1}^m\prod_{s\in S_i}s
\]
is a perfect $d$-th power.
\end{definition}

\begin{lemma}\label{lem:admissible-size}
Let $m\ge d \ge2$.
If $\mathcal F$ is a $(d,m)$-admissible family, then $|B|\le J-1$ for every $B\in\mathcal F$.
\end{lemma}

\begin{proof}
Suppose for contradiction that some $B\in\mathcal F$ contains distinct elements $b_1,\ldots,b_J$.
Choose a partition $m=q_1+\cdots+q_s$ with $d\le q_j\le J$.
For each $j$, read the indices of $b_1,\ldots,b_{q_j}$ cyclically modulo $q_j$, and put
\[
 S_i^{(j)}:=\{b_i,b_{i+1},\ldots,b_{i+d-1}\} \qquad \text{for } 1\le i\le q_j.
\]
Each $S_i^{(j)}$ is a $d$-element subset of $B$.
For fixed $j$, each of $b_1,\ldots,b_{q_j}$ occurs in exactly $d$ of these subsets. Thus,
\[
 \prod_{j=1}^s\prod_{i=1}^{q_j}\prod_{b\in S_i^{(j)}}b=\prod_{j=1}^s\left(\prod_{\ell=1}^{q_j}b_\ell\right)^d.
\]
These are $m$ subsets of $B$ with a perfect $d$th-power product, contrary to admissibility. Thus $|B|\le J-1$.
\end{proof}

\subsection{Lower bound constructions}

Fix integers $d,m\ge2$.
In this section, we construct subsets of $[n]$ belonging to $\Gamma_{dm,d}$ from $(d,m)$-admissible families of coefficient sets.
\begin{lemma}\label{lem:lower-schedule-construction}
Let $\mathcal C=(C_1,\ldots,C_T)$ be a $T$-tuple of sets satisfying $C_t\subseteq [t]$ for every $1\le t\le T$, and suppose that the family $\{C_1,\ldots,C_T\}$ is $(d,m)$-admissible.
Define
\[
    A_{\mathcal C}(n):=\bigcup_{t=1}^{T-1}\{cp:p\in I_t(n),\ p\text{ prime},\ c\in C_t\}\cup\{cp:\sqrt n<p\le n/T,\ p\text{ prime},\ c\in C_T\}.
\]
If $n>T^2$, then $A_{\mathcal C}(n)\in \Gamma_{dm,d}$ with
\[
    |A_{\mathcal C}(n)|=\sum_{t=1}^{T-1}|C_t|\left(\pi(n/t)-\pi(n/(t+1))\right)+|C_T|\left(\pi(n/T)-\pi(\sqrt n)\right).
\]
\end{lemma}

\begin{proof}
By construction, $A_{\mathcal C}(n)\subseteq [n]$, and every element has the form $cp$, where $c\le T$ and $p>\sqrt n>T$ is prime.
These representations are unique. Indeed, if $cp=c'p'$, then $p\nmid c'$ since $0<c'\le T <p$, so $p=p'$ and thus $c=c'$.

Suppose, for a contradiction, that distinct elements $a_1,\ldots,a_{dm}\in A_{\mathcal C}(n)$ have product equal to a perfect $d$th power.
Let $p_1,\ldots,p_s$ be the distinct primes appearing in their representations, and for each $1\le i\le s$, put
\[
    D_i:=\{c\in\mathbb N:cp_i\in\{a_1,\ldots,a_{dm}\}\}.
\]
Each $D_i$ is contained in one of the sets $C_1,\ldots,C_T$.
Since no $p_i$ divides any coefficient $c\le T$, its exponent in the selected product is exactly $|D_i|$.
Thus $|D_i|=dq_i$ for some $q_i\ge1$, and $\sum_{i=1}^s q_i=m$ since $dm=\sum_{i=1}^s|D_i|=d\sum_{i=1}^sq_i$.
Choose any partition of each $D_i$ into $q_i$ disjoint $d$-element sets $S_{i,1},\ldots,S_{i,q_i}$.
Then
\[
    \prod_{i=1}^s\prod_{j=1}^{q_i}\prod_{c\in S_{i,j}}c=\frac{\prod_{\ell=1}^{dm}a_\ell}{\left(\prod_{i=1}^s p_i^{q_i}\right)^d}
\]
is a perfect $d$th power.
This gives exactly $m$ many $d$-element subsets of members of $\{C_1,\ldots,C_T\}$ whose total product is a perfect $d$th power, contradicting $(d,m)$-admissibility.
Therefore, $A_{\mathcal C}(n)\in\Gamma_{dm,d}$.

Finally, the uniqueness of the representations gives
\[
    |A_{\mathcal C}(n)|=\sum_{t=1}^{T-1}|C_t|\left(\pi(n/t)-\pi(n/(t+1))\right)+|C_T|\left(\pi(n/T)-\pi(\sqrt n)\right).\qedhere
\]
\end{proof}

We next slightly enlarge the preceding lower bound construction by appending numbers arising from a $\mathcal H_{d,m}$-free prime-labeled graph.

\begin{lemma}\label{lem:graph-extension}
Let $m\ge d\ge2$, let $\mathcal C=(C_1,\ldots,C_T)$ satisfy the hypotheses of \cref{lem:lower-schedule-construction}, and let $n>T^2$ and $\sqrt n\le y\le n/T$. Let $G$ be an $\mathcal H_{d,m}$-free bipartite
graph whose vertices are labeled by distinct primes in $(T,y]$, with $pq\le n$ for every edge $\{p,q\}\in E(G)$. Then
\[
    F_{dm,d}(n)\ge |A_{\mathcal C}(n)|+e(G)-|C_T|\bigl(\pi(y)-\pi(\sqrt n)\bigr).
\]
\end{lemma}
\begin{proof}
Define
\[
\begin{aligned}
    A:=&\bigcup_{t=1}^{T-1} \{cp:p\in I_t(n),\ p\text{ prime},\ c\in C_t\} \ \cup\{cp:y<p\le n/T,\ p\text{ prime},\ c\in C_T\},
\end{aligned}
\]
and put $B=\{pq:\{p,q\}\in E(G)\}$.
As in \cref{lem:lower-schedule-construction}, we have
$A\in\Gamma_{dm,d}$ and
\[
    |A|=|A_{\mathcal C}(n)|-|C_T|\bigl(\pi(y)-\pi(\sqrt n)\bigr).
\]
Moreover, $B\subseteq[n]$ and $|B|=e(G)$. By construction, every prime factor of an element of $A$ is either at most $T$ or greater than $y$, whereas every prime factor of an element of $B$ belongs to $(T,y]$. In particular, the two sets are disjoint.

Suppose that $dm$ distinct elements of $A\cup B$ have a perfect $d$th-power product. By the disjointness of their prime supports, the product of the selected elements from $B$ is itself a perfect $d$th power. If any element of $B$ is selected, take the subgraph of $G$ consisting of edges corresponding to the elements chosen in $B$, with the vertex set being exactly the endpoints of the edges. Then this subgraph forms a member of $\mathcal H_{d,m}$, contradicting the hypothesis on $G$. Hence all selected elements belong to $A$, contradicting $A\in\Gamma_{dm,d}$.
Consequently, $A\cup B\in\Gamma_{dm,d}$, and the desired bound follows from $F_{dm,d}(n)\ge |A|+|B|$.
\end{proof}

\subsection{Convergence of $F_{dm,d}(n)/\pi(n)$}

We first provide useful lemmas to achieve our goal.
For integers $m,M\ge2$ and $n\ge1$, and a set $A\subseteq[n]$, define
\[
 \mathcal F_M(A):=\{\varnothing\}\cup\left\{B\subseteq[M]:\#\left\{p\in(M,n]\cap\mathbb P:bp\in A\text{ for every }b\in B\right\}\ge m \right\}.
\]

\begin{lemma}\label{lem:overlarge-fibers-negligible}
Let $d,m,M\ge2$ with $m\ge d$. 
Let $n>M^2$ and let $A\subseteq[n]$ belong to $\Gamma_{dm,d}$.

\begin{enumerate}
    \item $\mathcal F_M(A)$ is $(d,m)$-admissible and is closed under taking subsets;
    \item There exist sets $C_t\subseteq[t]$ for $1\le t<M$ such that $\{C_1,\ldots,C_{M-1}\}$ is $(d,m)$-admissible, and
\[
 \abs{A}\le\sum_{t=1}^{M-1}\abs{C_t}\bigl(\pi(n/t)-\pi(n/(t+1))\bigr) +(J-1)\pi(n/M) +(m-1)d\binom{M}{d}+O_{d,m}\left(\frac{n^{1-1/(2d)}}{(\log n)^{2-1/d}}\right).
 \]
\end{enumerate} 

\end{lemma}

\begin{proof}
(1) Let $B\in\mathcal F_M(A)$ and $S\subseteq B$.
If $S=\varnothing$, then $S\in\mathcal F_M(A)$ by definition.
Otherwise, $B$ is nonempty, so there are at least $m$ primes $p\in(M,n]$ such that $bp\in A$ for every $b\in B$.
Since $S\subseteq B$, the same primes satisfy $sp\in A$ for every $s\in S$. 
Thus $S\in\mathcal F_M(A)$, and so $\mathcal F_M(A)$ is closed under taking subsets.

Suppose for contradiction that $B_1,\ldots,B_m\in\mathcal F_M(A)$, allowing repetitions, contain $d$-element subsets $S_1,\ldots,S_m$, respectively, such that
\[
 \prod_{i=1}^m\prod_{s\in S_i}s
\]
is a perfect $d$th power.
Each $B_i$ is nonempty, so at least $m$ primes in $(M,n]$ are eligible for $B_i$.
Choose distinct such primes $p_1,\ldots,p_m$ successively; at each step fewer than $m$ primes have already been chosen.
The $dm$ integers $sp_i$, with $s\in S_i$ and $1\le i\le m$, belong to $A$ and are distinct, since $s\le M<p_i$ and thus the largest prime factor of $sp_i$ is $p_i$.
Their product is
\[
 \left(\prod_{i=1}^m p_i\right)^d\prod_{i=1}^m\prod_{s\in S_i}s,
\]
which is a perfect $d$th power. This contradicts $A\in\Gamma_{dm,d}$ and proves admissibility.

(2) We claim that there exists $A' \subseteq A$ of size at least $\abs{A}- d(m-1)\binom{M}{d}$ and for all $B \in \binom{[M]}{d}$, either $\# \{ p > \frac{n}{M} : Bp \subset A' \} \ge m $ or $\{ p > \frac{n}{M} : Bp \subset A' \}=\emptyset$ holds.

We construct $A'$ from the sequence described below. Define $A_0 \coloneqq A$, and for each positive integer $i$, define $A_{i}$ as follows. If there does not exist any $d$ element set $B$ such that $1 \le \#\{p > n/M : Bp \subseteq A_{i-1} \} \le m-1$, define $A_i \coloneqq A_{i-1}$. Otherwise, pick one such $B$ and take $A_i$ to be $A_{i-1}\setminus B\{p : p > n/M, Bp \subseteq A_{i-1} \}$. Define $A'$ to be the set $A_j$, with $j$ being the smallest integer such that $A_j=A_{j+1}$. Then by the definition of the sequence, any $d$-element subset $B$ of $[M]$ satisfies either $\#\{p > n/M : Bp \subseteq A' \} \ge  m$, or $\#\{p > n/M : Bp \subseteq A' \} = 0$. 
Observe that for given $B \in \binom{[M]}{d}$, we remove at most $(m-1)d$ elements from $A$ in this deletion process. As there are $\binom{M}{d}$ many possible choices for $B$, we have
\[
\abs{A'} \ge \abs{A}-d(m-1)\binom{M}{d}.
\]

It follows from (1) that
\[
\mathcal{B}:=\left\{B \in \binom{[M]}{d}: \#\{ p > \frac{n}{M} : Bp \subset A' \} \ge m\right\} \subset \mathcal F_M(A)
\]
is $(d,m)$-admissible. Note that for each $p>\frac{n}{M}$, by the definition of $A'$, each $d$-element subset of $C_{A'}(p)$ is in $\mathcal{B}$. Thus, by the definition of $(d,m)$-admissible families, $\{C_{A'}(p): p>\frac{n}{M}\}$ is also $(d,m)$-admissible.

For each $1\le t<M$, choose a set $C_t\subseteq[t]$
of maximum cardinality among $\{C_{A'}(p) : p \in I_t(n)\}$. If $I_t(n)$ contains no prime, simply take $C_t=\varnothing$. Then $\{C_1,\ldots,C_{M-1}\}$ is $(d,m)$-admissible, and
\[
 \#\{a\in A':\ell(a)>n/M\}=\sum_{t=1}^{M-1} \sum_{p\in I_t(n)} |C_{A'}(p)|\le \sum_{t=1}^{M-1}\abs{C_t} \bigl(\pi(n/t)-\pi(n/(t+1))\bigr).
\]
Finally, combining above bounds with the bound on $\#\left\{a\in A:\ell(a)\le n/M\right\}$ from 
Proposition~\ref{prop:upperbound}, we get the required bound:
\begin{align*}
 \abs{A}&\leq |A \setminus A'|+\#\{a\in A':\ell(a)>n/M\}+\#\{a\in A:\ell(a)\leq n/M\}\\
 &\le\sum_{t=1}^{M-1}\abs{C_t}\bigl(\pi(n/t)-\pi(n/(t+1))\bigr)+(J-1)\pi(n/M)\\
 &\quad +(m-1)d\binom{M}{d}+O_{d,m}\left(\frac{n^{1-1/(2d)}}{(\log n)^{2-1/d}}\right).\qedhere
\end{align*}
\end{proof}

Next we establish a weaker version of Theorem~\ref{conj:2}.

\begin{proposition}\label{prop:weak-asymptotic}
Let $m\ge d \ge 2$. There exists a constant $c_{dm,d}>0$ such that
\[
 F_{dm,d}(n)=c_{dm,d}\pi(n)+o(\pi(n)).
\]
\end{proposition}

\begin{proof}
Fix $M\ge2$. Choose a family $\mathcal C=(C_1,\ldots,C_{M-1})$ such that $C_t\subseteq[t]$ for every
$1\le t<M$ and $\{C_1,\ldots,C_{M-1}\}$ is $(d,m)$-admissible, which maximizes
\[
 \alpha_M:=\left[\sum_{t=1}^{M-1}|C_t|\left(\frac1t-\frac1{t+1}\right)+\frac{J-1}{M}\right].
\]
Define
\[
 \delta_M(n):=\max_{1\le s\le M}\left|\frac{\pi(n/s)}{\pi(n)}-\frac1s\right|.
\]
By the prime number theorem, $\delta_M(n)\to0$ as $n\to\infty$.

By Lemma~\ref{lem:lower-schedule-construction}, 
\begin{align}\label{eq:4.4-lower-combined}
 F_{dm,d}(n)&\ge\sum_{t=1}^{M-1}\abs{C_t}\bigl(\pi(n/t)-\pi(n/(t+1))\bigr)\notag\\
 &\ge\sum_{t=1}^{M-1}\abs{C_t}\left(\frac1t-\frac1{t+1}-2\delta_M(n)\right)\pi(n)\notag\\
 &\ge\left(\alpha_M-\frac{J-1}{M}-2(J-1)(M-1)\delta_M(n)\right)\pi(n).
\end{align}

On the other hand, applying Lemma~\ref{lem:overlarge-fibers-negligible} to an extremal set $A\subseteq[n]$ gives an admissible tuple $\mathcal D=(D_1,\ldots,D_{M-1})$ with $D_t\subseteq[t]$ such that
\begin{align}\label{eq:4.4-upper-combined}
 F_{dm,d}(n)&\le\sum_{t=1}^{M-1}\abs{D_t}\bigl(\pi(n/t)-\pi(n/(t+1))\bigr)+(J-1)\pi(n/M)\notag\\
 &\quad +(m-1)d\binom{M}{d}+O_{d,m}\left(\frac{n^{1-1/(2d)}}{(\log n)^{2-1/d}}\right).
\end{align}

By the definition of $\alpha_M$, dividing \eqref{eq:4.4-upper-combined} by $\pi(n)$ gives
\begin{align*}
 \frac{F_{dm,d}(n)}{\pi(n)} &\le \sum_{t=1}^{M-1}\abs{D_t} \left(\frac1t-\frac1{t+1}\right)+\frac{J-1}{M}+(J-1)(2M-1)\delta_M(n)+o(1)\\
 &\leq\alpha_M+(J-1)(2M-1)\delta_M(n)+o(1).
\end{align*}
All error terms here are uniform in the choice of $A$ for fixed $M$.

Since $\delta_M(n)\to0$ as $n \to \infty$, the upper and lower bounds yield
\[
 \alpha_M-\frac{J-1}{M}\le\liminf_{n\to\infty}\frac{F_{dm,d}(n)}{\pi(n)}\le\limsup_{n\to\infty}\frac{F_{dm,d}(n)}{\pi(n)}\le\alpha_M.
\]
The liminf and limsup are finite, by the upper bound with $M=2$.
Their difference is at most $(J-1)/M$ for every $M\ge2$.
Letting $M\to\infty$, they thus coincide, as required.
Moreover, $F_{dm,d}(n)\ge\pi(n)$, and letting $n\to\infty$ gives $c_{dm,d}\ge1$.
\end{proof}

\subsection{Proof of \cref{conj:2}} 
In this section, we prove \cref{conj:2}.
We first establish a weaker version, where $s$ and $c_j$ may depend on $n$. Later we remove the dependence on $n$ to complete the proof.

\begin{proposition}\label{prop:finite-sum-attained}
Let $d\ge 2$ and let $m\ge d$. For each sufficiently large $n$, there exist an integer $d-1\leq s(n)\leq J-1$ and positive integers $c_1(n)<c_2(n)<\ldots<c_{s(n)}(n)\leq n^{1/(d+1)}$ with $c_j(n)=j$ for $1\leq j\leq d-1$ such that
\[
        F_{dm,d}(n)=\sum_{j=1}^{s(n)}\pi(n/c_j(n))+O\left( \frac{n^{1-\frac{1}{2d}}}{(\log n)^{2-\frac{1}{d}}}\right).
\]
\end{proposition}
\begin{proof}
Throughout, let $n$ be sufficiently large and fix $n$.
Set $M=\lfloor n^{1/(d+1)}\rfloor$. Choose $\mathcal C=(C_1,\ldots,C_{M-1})$ satisfying $C_t\subseteq [t]$,  $\{C_1,\ldots,C_{M-1}\}$ is $(d,m)$-admissible, and maximizes
\[
\sum_{t=1}^{M-1}\abs{C_t}\bigl(1+\pi(n/t)-\pi(n/(t+1))\bigr).
\]
Note that $\sum_{t=1}^{M-1} \abs{C_t}\ll M\ll n^{1/(d+1)}$.

We claim that
\[
F_{dm,d}(n)=\sum_{t=1}^{M-1}\abs{C_t}\bigl(\pi(n/t)-\pi(n/(t+1))\bigr)+O\left( \frac{n^{1-\frac{1}{2d}}}{(\log n)^{2-\frac{1}{d}}}\right).
\]
First, we justify the upper bound. From the second part of \cref{lem:overlarge-fibers-negligible}, 
\begin{align*}
    F_{dm,d}(n) \le \sum_{t=1}^{M-1} \abs{C_t}(1+\pi(n/t)-& \pi(n/(t+1)))+  (J-1)\pi(n/M) 
    \\ & +(m-1)d\binom{M}{d}+O_{d,m}\left(\frac{n^{1-\frac{1}{2d}}}{(\log n)^{2-\frac{1}{d}}}\right).
\end{align*}
For our choice of $M=\lfloor n^{1/(d+1)} \rfloor $, we have
\[
(J-1)\pi(n/M) = O\left(\frac{n^{1-\frac{1}{d+1}}}{\log n}\right), \quad (m-1)d\binom{M}{d} = O\left(n^{1-\frac{1}{d+1}}\right).
\]
Since $\sum_{t=1}^{M-1} \abs{C_t}\ll n^{1/(d+1)}$, it follows that
\[
 F_{dm,d}(n)\le \sum_{t=1}^{M-1}\abs{C_t}(\pi(n/t)- \pi(n/(t+1)))+ O_{d,m}\left(\frac{n^{1-\frac{1}{2d}}}{(\log n)^{2-\frac{1}{d}}}\right).
\]
As for the lower bound, \cref{lem:lower-schedule-construction} implies that
\[
F_{dm,d}(n) \ge \sum_{t=1}^{M-1}\abs{C_t}(\pi(n/t)-\pi(n/(t+1))).
\]

Next we claim that $C_j=[j]$ for $1\leq j\leq d-1$, and 
\[|C_t|\le |C_{t+1}| \le |C_t|+1\]
for $1\le t\le M-2$. Indeed, for $1\leq j\leq d-1$, replacing $C_j$ by $[j]$ preserves admissibility by definition, and increases the weighted sum defined above if $C_j\neq [j]$, contradicting maximality. If $|C_t|>|C_{t+1}|$, replacing $C_{t+1}$ by $C_t$ also preserves admissibility and increases this sum.
Finally, if $|C_{t+1}|\ge |C_t|+2$, then
\[
    |C_{t+1}\cap[t]|\ge |C_{t+1}|-1>|C_t|.
\]
Replacing $C_t$ by $C_{t+1}\cap[t]$ again preserves admissibility and increases the same sum, a contradiction.
In the latter two replacements, admissibility is preserved since the new set is contained in a member of the original family, and family members may be chosen repeatedly in the definition of $(d,m)$-admissibility.

Let $s=|C_{M-1}|$. We have $s\leq J-1$ since  Lemma~\ref{lem:admissible-size} implies that $|C_t|\leq J-1$ for $1\leq t\leq M-1$. For each $1\leq j\leq s$, set $c_j=\min \{t: |C_t|=j\}$. Then we have $c_j=j$ for $1\leq j \leq d-1$. It follows from the above properties of $|C_t|$ that
\begin{equation}\label{eq:c_j}
\sum_{t=1}^{M-1}\abs{C_t}(\pi(n/t)- \pi(n/(t+1)))=\sum_{j=1}^{s}\pi(n/c_j)-|C_{M-1}|\pi(n/M).
\end{equation}
From our choice of $M$, $\abs{C_{M-1}}\pi(n/M)$ is at most $O(n^{1-1/(d+1)})$. This proves that there exists a sequence $\{c_j\}$ achieving the desired asymptotic of $F_{dm,d}(n)$.
\end{proof}

We are now ready to prove Theorem~\ref{conj:2}.

\begin{proof}[Proof of Theorem~\ref{conj:2}]
We begin by recalling the asymptotic formulas we have proved by now. By \cref{prop:finite-sum-attained}, we have
\begin{equation}\label{eq:asymptotics}
    F_{dm,d}(n)=\sum_{j=1}^{s(n)}\pi(n/c_j(n))+O\left( \frac{n^{1-\frac{1}{2d}}}{(\log n)^{2-\frac{1}{d}}}\right),
\end{equation}
where $d-1\le s(n)\leq J-1$ and $c_1(n)<c_2(n)<\ldots<c_{s(n)}(n)\leq n^{1/(d+1)}$ with $c_j(n)=j$ for $1\leq j\leq d-1$. Also, from \cref{prop:weak-asymptotic},
\[
\lim_{n\to \infty} \frac{F_{dm,d}(n)}{\pi(n)}= c_{dm,d}>0.
\]
Combining the above two estimates yields
\begin{equation}\label{eq:lim-conv}
    \lim_{n\to \infty} \sum_{j=1}^{s(n)} \frac{\pi(n/c_j(n))}{\pi(n)}=c_{dm,d}.
\end{equation}

By the prime number theorem, uniformly for $c\leq n^{1/(d+1)}$, 
\[
\begin{aligned}
\frac{\pi(n/c)}{\pi(n)}&=\frac{\log n}{c\log(n/c)}\left(1+O\left(\frac1{\log n}\right)\right)=\frac{\log n}{c\log(n/c)}+O\left(\frac1{c\log n}\right)\\
&=\frac1c+\frac{\log c}{c\log(n/c)}+O\left(\frac1{c\log n}\right)=\frac1c+O\left(\frac{1}{\log n}\right).
\end{aligned}
\]
Then from \cref{eq:lim-conv} and the previous estimate, for sufficiently large $n$, 
\[
\sum_{j=1}^{s(n)}\frac{\pi(n/c_j(n))}{\pi(n)} = \sum_{j=1}^{s(n)}\left(\frac{1}{c_j(n)}+O\left(\frac{1}{\log n} \right)\right).
\]
It follows that
\begin{equation}\label{eq:ckd}
\lim_{n\to \infty} \sum_{j=1}^{s(n)} \frac{1}{c_j(n)}=c_{dm,d}.
\end{equation}

On the other hand, fix $n$ and let $\mathcal C=(C_1,\ldots,C_{M-1})$ be the admissible tuple chosen in the proof of Proposition~\ref{prop:finite-sum-attained}. Let $C_M=C_{M-1}$; then $\mathcal C'=(C_1,\ldots,C_{M-1}, C_M)$ is still admissible.
Using \cref{lem:lower-schedule-construction} and the telescoping identity in~\eqref{eq:c_j}, we have
\begin{align}
    F_{dm,d}(N)&\ge |A_{\mathcal C'}(N)| \notag\\
    &=\sum_{t=1}^{M-1}\abs{C_t}(\pi(N/t)- \pi(N/(t+1)))+|C_{M-1}| (\pi(N/M)-\pi(\sqrt{N}))\notag\\
    &=\sum_{j=1}^{s(n)}\pi(N/c_j(n))-|C_{M-1}| \pi(N/M)+|C_{M-1}| (\pi(N/M)-\pi(\sqrt{N}))\notag\\
    &=\sum_{j=1}^{s(n)}\pi(N/c_j(n))-s(n)\pi(\sqrt N). \label{eq:admc}
\end{align}
for all sufficiently large $N$. Dividing by $\pi(N)$ and letting $N\to\infty$ gives
\[
    \sum_{j=1}^{s(n)}\frac1{c_j(n)}\le c_{dm,d}.
\]
Combining this inequality with equation~\eqref{eq:ckd}, \cref{lem:gap-sums} implies that
\[
    \sum_{j=1}^{s(n)}\frac1{c_j(n)}=c_{dm,d}
\]
for all sufficiently large $n$.

From \cref{lem:finite-representations}, there are only finitely many sets of positive integers with size at most $J-1$ such that the reciprocal sum equals $c_{dm,d}$. Denote this finite collection of sets by $\mathcal{G}$. From \cref{lem:finite-sequence}, there exists a constant $C_0>0$ and an integer $1\leq r\le 2J$ such that
\[
\left|\sum_{c\in P}\pi(n/c)-\sum_{c\in Q}\pi(n/c)\right| \geq C_0\frac{n}{(\log n)^{r+1}} 
\]
holds for all sufficiently large $n$ and all $P,Q\in \mathcal{G}$ with $P\neq Q$.

Let $n$ be a sufficiently large number. For the sake of contradiction, assume that $\{c_j(n)\}$ and $\{ c_j(n+1)\}$ are different. Then from the above equation,
\[
\left|\sum_{j=1}^{s(n)}\pi(n/c_j(n))-\sum_{j =1}^{s(n+1)}\pi(n/c_j(n+1))\right| \geq C_0\frac{n}{(\log n)^{r+1}} 
\]
holds. Thus, from \cref{eq:asymptotics},
\begin{align*}
    |F_{dm,d}(n)-F_{dm,d}(n+1)| & \geq C_0\frac{n}{(\log n)^{r+1}} -O\left(\frac{n^{1-\frac{1}{2d}}}{(\log n)^{2-\frac{1}{d}}}\right) \\ 
    & =(C_0-o(1))\frac{n}{(\log n)^{r+1}}.
\end{align*}
However, $F_{dm,d}(n)-F_{dm,d}(n+1)\in \{0,-1\}$, a contradiction. 

Thus, all the sequences $\{s(n)\}$ and $\{c_j(n)\}$ are eventually constant. Thus there exists a positive integer $d-1\leq s \le J-1$ and integers $c_1<c_2<\ldots<c_s$ with $c_j=j$ for $1\leq j\leq d-1$ such that
\[
    F_{dm,d}(n) = \sum_{j=1}^{s}\pi(n/c_j)+O_{d,m}\left(\frac{n^{1-\frac{1}{2d}}}{(\log n)^{2-\frac{1}{d}}}\right).
\]
The uniqueness of $s$ and $c_j$'s follows directly from \cref{lem:finite-sequence}, since the difference between two distinct fixed prime sums cannot be $O_{d,m}(n^{1-1/(2d)}/(\log n)^{2-1/d})$.

It remains to prove the lower bounds for the error term. Fix a sufficiently large integer $n_0$ for which $s(n_0)=s$ and $c_j(n_0)=c_j$ for every $1\le j\le s$. Let $\mathcal C'$ be the admissible tuple used in \eqref{eq:admc} with $n=n_0$, and put $T=\lfloor n_0^{1/(d+1)}\rfloor$. Thus $T$ and $\mathcal C'$ are fixed, and by \eqref{eq:admc},
\[
    |A_{\mathcal C'}(n)|=\sum_{j=1}^s\pi(n/c_j)-s\pi(\sqrt n)
\]
for all sufficiently large $n$.

Let $\sqrt n\le y\le n/T$. For any $\mathcal H_{d,m}$-free bipartite graph $G$ whose vertices are labeled by distinct primes in $(T,y]$ and whose edge products are at most $n$, \cref{lem:graph-extension} with $|C_T|=s$ gives, on writing
\[
    R_{d,m}(n):=F_{dm,d}(n)-\sum_{j=1}^s\pi(n/c_j),
\]
the general inequality
\begin{equation}\label{eq:graph-remainder}
    R_{d,m}(n)\ge e(G)-s\pi(y).
\end{equation}

For $d\ge3$, take the graph in \cref{lem:prime-labelled-remainder}
and apply \eqref{eq:graph-remainder} with $y=n^{\theta_{d,m}}$. Since $\theta_{d,m}<1$, we have $y\le n/T$ for sufficiently large $n$ and $\pi(n^{\theta_{d,m}})=o(e(G))$, giving the first lower bound.

Finally, suppose that $m<d^2-d+1$. By the classical bound for the extremal number $\ex(v,C_4)\gg v^{3/2}$ (see \cite[Theorem~3.4]{FS13}) and the fact that every graph has a spanning bipartite subgraph with at least half of its edges, there exists a $C_4$-free bipartite graph $G$ whose vertices are labeled by the primes in $(T,\sqrt n]$, with
\[
    e(G)\gg\bigl(\pi(\sqrt n)-\pi(T)\bigr)^{3/2}\asymp\frac{n^{3/4}}{(\log n)^{3/2}}.
\]
By \cref{lem:C4-free}, $G$ is $\mathcal H_{d,m}$-free. Applying \eqref{eq:graph-remainder} with $y=\sqrt n$ gives
\[
    R_{d,m}(n)\ge e(G)-s\pi(\sqrt n)\gg_{d,m}\frac{n^{3/4}}{(\log n)^{3/2}}.\qedhere
\]
\end{proof}

The following corollary is useful in explicitly determining $c_j$'s; see Section~\ref{sec:explicit-tools}.
\begin{corollary}\label{cor:optimal-coefficients}
    Let $m \ge d\geq 2$. Let $1=c_1<\cdots<c_s$ be the integers given by Theorem~\ref{conj:2}. Then the following statements hold.
    \begin{enumerate}
   \item There exists a $(d,m)$-admissible family $\{B_1,\ldots,B_s\}$ such that $B_j\subseteq[c_j]$ and $|B_j|=j$
    for every $1\leq j\leq s$.

    \item If $a_1<\cdots<a_u$ are positive integers and $\{A_1,\ldots,A_u\}$ is a $(d,m)$-admissible family satisfying $A_j\subseteq[a_j]$ and $|A_j|=j$ for every $1\leq j\leq u$, then
    \[
        \sum_{j=1}^u\frac1{a_j}\leq c_{dm,d}.
    \]
\end{enumerate}
\end{corollary}
\begin{proof}
(1) By the proofs of \cref{prop:finite-sum-attained,conj:2}, we may fix a sufficiently large $n$ and a maximizing admissible tuple $(C_1,\ldots,C_{M-1})$ for which $c_j=\min\{1\le t<M:|C_t|\ge j\}$ for $1\le j\le s$.
Since the sizes $|C_t|$ start at one and increase by at most one at each step, we have $|C_{c_j}|=j$. Thus, setting $B_j:=C_{c_j}$ gives $|B_j|=j$ and $B_j\subseteq[c_j]$ for every $j$.
The family $\{B_1,\ldots,B_s\}$ is $(d,m)$-admissible as a subfamily of $\{C_1,\ldots,C_{M-1}\}$.

(2) We construct a tuple from the given sets $A_1,\ldots,A_u$. 
Put $A_0:=\varnothing$. For each $1\le t\le a_u$, define $C_t:=A_i$ with $i=\#\{1\le j \le u:\ a_j\le t\}$.
Thus $C_t=\varnothing$ if $t<a_1$. Otherwise, $a_i$ is the largest of the integers $a_1,\ldots,a_u$ that does not exceed $t$, so $C_t=A_i\subseteq[a_i]\subseteq[t]$. The family $\{C_1,\ldots,C_{a_u}\}$ is $(d,m)$-admissible since each nonempty $C_t$ is one of the given sets $A_i$. 
By construction, $|C_t|=\#\{1\le j \le u:\ a_j\le t\}$ and $|C_{a_u}|=u$.

Apply \cref{lem:lower-schedule-construction} to $\mathcal C=(C_1,\ldots,C_{a_u})$. For all sufficiently large $n$, a similar computation as in equation~\eqref{eq:admc} gives
\begin{align*}
    F_{dm,d}(n)&\ge |A_{\mathcal C}(n)|\\
    &=\sum_{t=1}^{a_u-1}|C_t|\bigl(\pi(n/t)-\pi(n/(t+1))\bigr)+u\bigl(\pi(n/a_u)-\pi(\sqrt n)\bigr)\\
    &=\sum_{j=1}^u\pi(n/a_j)-u\pi(\sqrt n).
\end{align*}
Dividing by $\pi(n)$ and letting $n\to \infty$, we obtain $\sum_{j=1}^u 1/a_j \le c_{dm,d}$ by the prime number theorem and \cref{conj:2}.
\end{proof}

\subsection{Some quick applications}

We first consider the special cases $J=d$ and $J=d+1$.
\begin{corollary}\label{cor:J_d_dplus1}
Let $d\geq 2$ and $m\geq d$.
Then
\[
    c_{dm,d}\leq \sum_{j=1}^{J-1}\frac{1}{j},
\]
with equality if and only if the family $\{[J-1]\}$ is $(d,m)$-admissible. In the equality case, we have
\[
    F_{dm,d}(n)=\sum_{j=1}^{J-1}\pi(n/j)+O_{d,m}\left(\frac{n^{1-1/(2d)}}{(\log n)^{2-1/d}}\right).
\]
In particular, equality holds whenever $J\in\{d,d+1\}$.
\end{corollary}
\begin{proof}
Let $1=c_1<\cdots<c_s$ be the integers given by Theorem~\ref{conj:2}. Since $s\leq J-1$ and $c_j\geq j$, we have
\[
    c_{dm,d}=\sum_{j=1}^s\frac{1}{c_j} \leq \sum_{j=1}^{J-1}\frac{1}{j},
\]
with equality if and only if $s=J-1$ and $c_j=j$ for every $1\leq j\leq J-1$.

By Corollary~\ref{cor:optimal-coefficients}, there exists a $(d,m)$-admissible family $\{B_1,\ldots,B_s\}$ with $B_j\subseteq[c_j]$ and $|B_j|=j$ for every $1\leq j\leq s$.
Thus, in the equality case, we have $B_{J-1}=[J-1]$, and hence $\{[J-1]\}$ is $(d,m)$-admissible.
Conversely, if $\{[J-1]\}$ is $(d,m)$-admissible, then so is $\{[1],\ldots,[J-1]\}$, and Corollary~\ref{cor:optimal-coefficients} gives $c_{dm,d}\geq \sum_{j=1}^{J-1}1/j.$ The claimed asymptotic formula in the equality case now follows from Theorem~\ref{conj:2}.

Finally, we show that $\{[J-1]\}$ is $(d,m)$-admissible whenever $J\in\{d,d+1\}$.
If $J=d$, this is immediate since $[J-1]$ contains no $d$-element subset.
If $J=d+1$, then $d\nmid m$, and the only $d$-element subset of $[J-1]=[d]$ is $[d]$ itself.
By Bertrand's postulate, there exists a prime $p$ with $d/2<p\leq d$. Since $v_p(d!)=1$, we have $v_p((d!)^m)=m\not\equiv 0\pmod d.$ Thus $(d!)^m$ is not a perfect $d$th power, proving that $\{[d]\}$ is $(d,m)$-admissible.
\end{proof}

Next we prove the following corollary.

\begin{corollary}\label{cor:J-1}
Let $m \ge d\ge2$ be integers.
Then there exist positive integers $c_1<c_2<\ldots<c_{J-1}$ such that
\[
    F_{dm,d}(n) = \sum_{i=1}^{J-1}\pi(n/c_i)+o(\pi(n)).
\]
\end{corollary}

\begin{proof}
By \cref{conj:2}, there exist distinct positive integers $c_1,\ldots,c_s$, with $1\le s\le J-1$, such that
\[
    c_{dm,d}=\sum_{j=1}^s\frac1{c_j}.
\]

If $d=2$, then $J\in\{2,3\}$, and the result follows from \cref{cor:J_d_dplus1}. Thus we may assume that $d\geq3$,
so that $s\geq2$ and $c_s\geq2$.

Whenever $s<J-1$, we may replace the largest denominator $q$ in the reciprocal sum by $q+1$ and $q(q+1)$, using the identity
\[
    \frac1q=\frac1{q+1}+\frac1{q(q+1)}.
\]
The two new denominators are distinct and larger than all the remaining denominators. Repeating this operation, we obtain positive integers $d_1<\cdots<d_{J-1}$ such that
\[
    c_{dm,d}=\sum_{j=1}^{J-1}\frac1{d_j}.
\]
The prime number theorem now gives the desired conclusion.
\end{proof}

\section{Explicit asymptotic formulas for $d=2, 3, 4, 5$}\label{sec:explicit-tools}
In this section, we determine the denominators in \cref{conj:2} for several values of $d$. Throughout, let $m\geq d\geq 2$, put $J=J(m,d)$, and write
\[
    \Pi_D(n):=\sum_{c\in D}\pi(n/c)
\]
for a finite set $D$ of positive integers.

We outline the common approach used to determine the main term before addressing each case. 
Let $D=\{c_1,\ldots,c_s\}$, where $c_1<\cdots<c_s$, be the denominator set given by \cref{conj:2}.
Then, we have $c_j=j$ for $1\leq j\leq d-1$. By Corollary~\ref{cor:optimal-coefficients}(1), there exists a
$(d,m)$-admissible family $\{B_1,\ldots,B_s\}$ satisfying $B_j\subseteq[c_j]$ and $|B_j|=j$. For convenience, set $c_j=\infty$ for $s<j\leq J-1$, with the convention $1/\infty=0$. Thus 
\[
    c_{dm,d}=\sum_{j=1}^{J-1}\frac1{c_j}.
\]

To determine $D$, we first use restrictions on admissible families to obtain upper bounds on this reciprocal sum.
We then exhibit an admissible family attaining the largest possible sum.
In particular, if $\{B\}$ is not $(d,m)$-admissible for every $b$-element subset $B$ of $[T]$, then $c_b\geq T+1$. 
Similarly, if $c_d=d$ and $\{[d],B\}$ is not $(d,m)$-admissible for every $b$-element subset $B$ of $[T]$, then $c_b\ge T+1$.

Once the denominators are determined, the asymptotic formula with the desired error term follows directly from \cref{conj:2}. We begin by providing the explicit data for each case, and conclude the section by deriving the claimed asymptotics.

\subsection{Finite data for the exceptional cases}
In this subsection, we provide explicit admissible and non-admissible families. Recall that a family is $(d,m)$-admissible if no $m$ choices of $d$-element subsets of its members have total product a perfect $d$th power. 
Both the members and the chosen subsets may be repeated. 

\begin{lemma}\label{lem:explicit-coefficient-data}
The following statements hold.
\begin{enumerate}
\item Each family in \cref{tab:explicit-lower-data} is $(d,m)$-admissible for the indicated values of $d,m$.
\item For each row of \cref{tab:explicit-upper-data} and every $B\in\binom{[T]}b$, there exist $m$ sets of size $d$ with total product a perfect $d$th power, each chosen from $\binom Bd$ together with the additional set in the last column, if one is listed. Repetitions of the chosen sets are allowed.
\item For each row of \cref{tab:explicit-upper-mixed-data}, the indicated family is not $(5,m)$-admissible for every choice in the listed ranges.
\end{enumerate}
\end{lemma}

\begin{table}[H]
\centering
\begin{tabular}{ccl}
\toprule
$d$ & $m$ & Family\\
\midrule
3 & $5$ & $\{\{1,2,3,5\}\}$\\
\midrule
4&$6,11$&$\{\{1,2,3,5,7\}\}$\\
4&7&$\{[4],\{1,2,5,6,7\},\{1,2,5,7,11,13\}\}$\\
\midrule
5&7&$\{[5],\{3,4,5,6,7,8\}\}$\\
5&8 &$\{\{1,2,3,4,5,7\},\{1,2,3,11,13,17,19\}\}$\\
5&9 &$
 \left\{\begin{gathered}
   \{1,2,3,4,5,7\},\ \{1,2,3,10,11,13,17\},\\
   \{1,2,3,11,13,17,19,23\}
 \end{gathered}\right\}$\\
5&$13,19$&$\{[5],\{1,2,3,7,11,13\}\}$\\
5&14&$\{[5],\{1,2,5,6,7,11\}\}$\\
\bottomrule
\end{tabular}
\caption{Admissible families.}
\label{tab:explicit-lower-data}
\end{table}

\begin{table}[H]
\centering
\begin{tabular}{ccccc}
\toprule
$d$ & $m$ & $b$ & $T$ & Additional set\\
\midrule
3 & $5$ & 5 & $T\ge b$ & $\varnothing$\\
3 & $5$ & 4 & 4 & $\varnothing$\\
\midrule
4&$6,11$&5&6& $\varnothing$\\
4&$6,11$&5&10&$[4]$\\
4&7&5&6& $\varnothing$ \\
4&7&6&10&$\varnothing$\\
4&7&6&12&$[4]$\\
\midrule
5&7&6&6& $\varnothing$ \\
5&7&6&7&$[5]$\\
5&$13,14,19$&6&10& $\varnothing$ \\
5&$13,19$&6&12&$[5]$\\
\bottomrule
\end{tabular}
\caption{Obstructions. Each row applies to every $B\in\binom{[T]}b$, with $\varnothing$ denoting no additional set.
An entry $T\ge b$ allows every such $T$.}
\label{tab:explicit-upper-data}
\end{table}

\begin{table}[H]
\centering
\begin{tabular}{ccl}
\toprule
$m$ & Family & Ranges \\
\midrule
8 & $\{[6]\}$ & \\
8 & $\{C\}$ & $C\in\binom{[12]}7$ \\
8 & $\{[5],B,C\}$ & $B\in\binom{[7]}6,\ C\in\binom{[18]}7$ \\
8 & $\{[5],B,C\}$ & $B\in\binom{[8]}6,\ C\in\binom{[14]}7$ \\
\midrule
9 & $\{[6]\}$ & \\
9 & $\{C\}$ & $C\in\binom{[12]}7$ \\
9 & $\{D\}$ & $D\in\binom{[16]}8$ \\
9 & $\{[5],D\}$ & $D\in\binom{[18]}8$ \\
9 & $\{[5],B,D\}$ & $B\in\binom{[7]}6,\ D\in\binom{[22]}8$ \\
9 & $\{[5],B,C\}$ & $B\in\binom{[8]}6,\ C\in\binom{[16]}7$ \\
9 & $\{U,B,C\}$ & $U\in\binom{[6]}5,\ B\in\binom{[7]}6,\ C\in\binom{[16]}7$ \\
\bottomrule
\end{tabular}
\caption{Additional non-admissible families for fifth powers.}
\label{tab:explicit-upper-mixed-data}
\end{table}

\begin{proof}
The assertions are verified in \cref{app:explicit-finite-checks,app:explicit-mixed-checks} using an exact finite recursion and, for the mixed fifth-power cases, an incidence calculation combined with linear algebra.
The accompanying program \texttt{verify\_coefficients.cpp} reproduces all the finite checks.
\end{proof}

We now give explicit asymptotic formulas of $F_{dm,d}(n)$ for each $2 \le d \le 5$.

\subsection{Explicit asymptotic formulas for squares and cubes}\label{sec:explicit-2-3-powers}

\begin{theorem}
Let $d\in\{2,3\}$ and let $m\ge d$ be fixed. Put
\[
 D_d(m)=
 \begin{cases}
  [d-1],       & d\mid m,\\
  \{1,2,3,5\}, & (d,m)=(3,5),\\
  [d],         & \text{otherwise}.
 \end{cases}
\]
Then
\[
 F_{dm,d}(n)=\Pi_{D_d(m)}(n)+O_m\left(\frac{n^{1-1/(2d)}}{(\log n)^{2-1/d}}\right).
\]
\end{theorem}

\begin{proof}
    If $J=d$ or $J=d+1$, the claimed asymptotics follow from \cref{cor:J_d_dplus1}. This treats all the cases except for the case when $d=3$, $m=5$. In this case, the first two rows of \cref{tab:explicit-upper-data} show that $c_4 \ge 5$ and $s \le 4$. As $c_3 \ge 3$, we have the explicit bound
    \[
    c_{15, 3} \le 1+ \frac{1}{2} +\frac{1}{3} +\frac{1}{5}.
    \]
    
    From the $(3,5)$-admissibility of the family $\{\{1, 2, 3, 5\}\}$ given in \cref{tab:explicit-lower-data}, we have the matching lower bound construction achieving the same asymptotics, and thereby conclude the proof of the theorem.
\end{proof}

\subsection{Explicit asymptotic formulas for fourth powers}\label{sec:explicit-fourth-powers}

\begin{theorem}\label[theorem]{thm:explicit-fourth-powers}
Let $m\ge4$ and define
\[
 D_4(m):=
 \begin{cases}
  \{1,2,3,5,7\},&m\in\{6,11\},\\
  \{1,2,3,4,7,13\},&m=7,\\
  [3],&4\mid m,\\
  [4],&\text{otherwise}.
 \end{cases}
\]
Then
\[
 F_{4m,4}(n)=\Pi_{D_4(m)}(n)+O_m\left(\frac{n^{7/8}}{(\log n)^{7/4}}\right).
\]
\end{theorem}

\begin{proof}
If $m\notin\{6,7,11\}$, apply \cref{cor:J_d_dplus1}; here $J=4$ if $4\mid m$ and $J=5$ otherwise. We treat the three exceptional values.

Write $D_4(m)=\{a_1,\ldots,a_{J-1}\}$ with $a_1<\cdots<a_{J-1}$. For each $1\le j\le J-1$, the corresponding row of \cref{tab:explicit-lower-data} provides a member $L_j$ of the listed family such that $|L_j\cap[a_j]|\ge j$. Choose a $j$-element set $A_j\subseteq L_j\cap[a_j]$. Since each $A_j$ is contained in a member of the same $(4,m)$-admissible family, $\{A_1,\ldots,A_{J-1}\}$ is also $(4,m)$-admissible.
Thus, by Corollary~\ref{cor:optimal-coefficients},
\[
    c_{4m,4}\geq\sum_{a\in D_4(m)}\frac1a.
\]

Let $c_1<\cdots<c_s$ be the denominators given by \cref{conj:2}.
Then $c_j=j$ for $1\le j\le3$. For convenience, put $c_j=\infty$ for $s<j\le J-1$, with $1/\infty=0$. Thus
\[
    c_{4m,4}=1+\frac12+\frac13+\sum_{j=4}^{J-1}\frac1{c_j}.
\]
By \cref{cor:optimal-coefficients}, there is a $(4,m)$-admissible family $\{B_1,\ldots,B_s\}$ such that $B_j\subseteq[c_j]$ and $|B_j|=j$ for every $1\le j\le s$.

If $c_j\le T$, then $B_j$ is a $j$-element subset of $[T]$.
Hence, whenever \cref{tab:explicit-upper-data} rules out every $j$-element subset of $[T]$ as a member of such an admissible family, we must have $c_j\ge T+1$. In particular, if $c_4=4$, then $B_4\subseteq[4]$ and $|B_4|=4$, so $B_4=[4]$.
In this case, the rows of the table with additional set $[4]$ also apply.

First suppose that $m\in\{6,11\}$, so $J=6$. The third row of \cref{tab:explicit-upper-data} gives $c_5\ge7$. If $c_4=4$, then the fourth row gives $c_5\ge11$, and so
\[
    \frac1{c_4}+\frac1{c_5} \le \frac14+\frac1{11} < \frac15+\frac17.
\]
This contradicts the lower bound obtained above, which gives
\[
    \frac1{c_4}+\frac1{c_5}\ge\frac15+\frac17.
\]
Thus $c_4\ge5$. Since $c_5\ge7$, we also have
\[
    \frac1{c_4}+\frac1{c_5}\le\frac15+\frac17.
\]
Equality must therefore hold. As $1/c_4\le1/5$ and $1/c_5\le1/7$, both inequalities must be equalities.
Thus $(c_4,c_5)=(5,7)$.

Now suppose that $m=7$, so $J=7$. The fifth and sixth rows of \cref{tab:explicit-upper-data} give $c_5\ge7$ and $c_6\ge11$, respectively. The lower bound obtained above gives
\[
    \frac1{c_4}+\frac1{c_5}+\frac1{c_6} \ge \frac14+\frac17+\frac1{13}.
\]
If $c_4\ge5$, then
\[
    \frac1{c_4}+\frac1{c_5}+\frac1{c_6} \le \frac15+\frac17+\frac1{11} < \frac14+\frac17+\frac1{13},
\]
a contradiction. Since $c_3=3$, it follows that $c_4=4$.
The seventh row of \cref{tab:explicit-upper-data} now gives $c_6\ge13$. Thus,
\[
    \frac1{c_5}+\frac1{c_6}\le\frac17+\frac1{13},
\]
while the lower bound gives the reverse inequality.
Since $c_5\ge7$ and $c_6\ge13$, equality forces $(c_5,c_6)=(7,13)$.

We have thus identified the denominator set as $D_4(m)$ in all three exceptional cases. Applying \cref{conj:2} with $d=4$ finishes the proof.
\end{proof}

\subsection{Explicit asymptotic formulas for fifth powers}\label{sec:explicit-fifth-powers}

\begin{theorem}\label[theorem]{thm:explicit-fifth-powers}
For $m\ge5$, put
\[
 D_5(m)=
 \begin{cases}
  [5]\cup\{8\},       &m=7,\\
  [5]\cup\{7,19\},    &m=8,\\
  [5]\cup\{7,17,23\}, &m=9,\\
  [5]\cup\{13\},      &m\in\{13,19\},\\
  [5]\cup\{11\},      &m=14,\\
  [4],                &5\mid m,\\
  [5],                &\text{otherwise}.
 \end{cases}
\]
Then
\[
 F_{5m,5}(n)=\Pi_{D_5(m)}(n)+O_m\left(\frac{n^{9/10}}{(\log n)^{9/5}}\right).
\]
\end{theorem}

\begin{proof}
We have $J=5$ if $5\mid m$.
If $5\nmid m$, then $J=6$ except for $m\in\{7,8,9,13,14,19\}$. Among these six values, $J=7$ for $m\in\{7,13,14,19\}$ and $J=m$ for $m\in\{8,9\}$.
The asserted formula follows from \cref{cor:J_d_dplus1} whenever $J\in\{5,6\}$. It therefore remains to treat the six exceptional values of $m$.

Let $c_1<\cdots<c_s$ be the denominators given by \cref{conj:2}.
Then $c_j=j$ for $1\le j\le4$. Put $c_j=\infty$ for $s<j\le J-1$, with $1/\infty=0$. Thus 
\[
    c_{5m,5}=\sum_{j=1}^{4}\frac1j+\sum_{j=5}^{J-1}\frac1{c_j}.
\]
By \cref{cor:optimal-coefficients}, there is a $(5,m)$-admissible family $\{B_1,\ldots,B_s\}$ with $B_j\subseteq[c_j]$ and $|B_j|=j$. If $c_j\le T$, then $B_j$ is a $j$-element subset of $[T]$. In particular, if $c_5=5$, then $B_5=[5]$, so the rows of the upper-bound tables involving $[5]$ apply.

    First, we address the case when $J=7$. We treat the cases $m=7$, $m\in \{ 13, 19\}$, and $m=14$ separately. For $m=14$, the tenth row of \cref{tab:explicit-upper-data} gives $c_6\ge11$. Since $c_5\ge5$, we obtain $c_{70,5}\le \sum_{j=1}^5 1/j+1/11$, with equality only if $(c_5,c_6)=(5,11)$. 
    Now, consider the case when $m=7$. Referring to the eighth row of \cref{tab:explicit-upper-data}, we know that $c_6 \ge 7$ holds. Moreover, the ninth row of the same table shows that $c_6 \ge 8$ holds whenever $c_5=5$. As $1/5+1/8>1/6+1/7$, we conclude that $c_{35, 5}\le \sum_{j=1}^{5}1/j + 1/8$, with the two sides being equal precisely when $(c_5, c_6)=(5,8)$ holds. 

    Next, we consider the case when $m \in \{13, 19 \}$. From the tenth row of \cref{tab:explicit-upper-data}, we know that $c_6 \ge 11$ holds. Also, the last row shows that whenever $c_5=5$, $c_6 \ge 13$ holds. As in the previous case, from $1/6+1/11<1/5+1/13$, we obtain
    \[
    c_{5m,5} \le \sum_{j=1}^5 \frac{1}{j}+ \frac{1}{13}
    \]
    with equality holding only when $(c_5, c_6)= (5, 13)$.

    Next, we consider the case when $J=8$, which is the case precisely when $m=8$. From the first two rows of \cref{tab:explicit-upper-mixed-data}, we know that $c_6 \ge 7$ and $c_7 \ge 13$. If $c_5 =5$, the third row shows that $c_6=7$ implies $c_7\ge 19$. Similarly from the fourth row, we know that if $c_5=5$ holds, $c_6=8$ implies $c_7\ge 15$.

    By comparing 
    \[\frac{1}{5}+\frac{1}{7}+\frac{1}{19}, \quad \frac{1}{5}+\frac{1}{8}+\frac{1}{15},\quad \frac{1}{5}+\frac{1}{9}+\frac{1}{13},\quad \frac{1}{6}+\frac{1}{7}+\frac{1}{13},\] we conclude that the main term in the case when $m=8$ is bounded above as
    \[
    c_{40,5} \le \sum_{j=1}^5 \frac{1}{j}+ \frac{1}{7} + \frac{1}{19},
    \]
    with equality holding only if $(c_5, c_6, c_7)= (5, 7, 19)$.

    Finally, we consider the case when $J=9$, which is the case only when $m=9$. From the first three rows of the second half of \cref{tab:explicit-upper-mixed-data}, we know that $c_6 \ge 7$, $c_7 \ge 13$, and $c_8 \ge 17$ all hold. Then the fourth row shows that $c_8 \ge 19$ whenever $c_5= 5$. Similarly, from the fifth and sixth rows of the same part of the table, we observe that if $c_5 =5$, $c_8 \ge 23$ whenever $c_6 = 7$ holds, and $c_7 \ge 17$ whenever $c_6 \le 8$ holds. For the case when $c_5 \ge 6$, refer to the last row of \cref{tab:explicit-upper-mixed-data} to observe that whenever $c_5=6$ and $c_6=7$, then $c_7 \ge 17$ holds. 
    
    When $c_5=6$ and $c_6=7$, the bound $c_7\ge17$ also gives $c_8\ge18$, since the finite denominators are strictly increasing.
The bounds above give
\[
    \sum_{j=5}^{8}\frac1{c_j}\le
    \begin{cases}
        \frac15+\frac17+\frac1{17}+\frac1{23},
            & c_5=5,\ c_6=7,\\[2mm]
        \frac15+\frac18+\frac1{17}+\frac1{19},
            & c_5=5,\ c_6=8,\\[2mm]
        \frac15+\frac19+\frac1{13}+\frac1{19},
            & c_5=5,\ c_6\ge9,\\[2mm]
        \frac16+\frac17+\frac1{17}+\frac1{18},
            & c_5=6,\ c_6=7,\\[2mm]
        \frac16+\frac18+\frac1{13}+\frac1{17},
            & c_5\ge6,\ c_6\ge8.
    \end{cases}
\]
The first of these five bounds is strictly larger than each of the other four. On the other hand, the admissible family for $m=9$ in \cref{tab:explicit-lower-data}, together with \cref{cor:optimal-coefficients}, gives
\[
    \sum_{j=5}^{8}\frac1{c_j} \ge \frac15+\frac17+\frac1{17}+\frac1{23}.
\]
Thus only the first case, namely $c_5=5$ and $c_6=7$, is possible. In this case $c_7\ge17$ and $c_8\ge23$, so
\[
    \frac1{c_7}+\frac1{c_8}\le\frac1{17}+\frac1{23}.
\]
The lower bound gives the reverse inequality. Thus both terms attain their respective upper bounds, and $(c_7,c_8)=(17,23)$.
This identifies the denominator set for $m=9$ as $[5]\cup\{7,17,23\}$.

For the other exceptional values of $m$, the lower bound from \cref{tab:explicit-lower-data} similarly attains the upper bound proved in each case. The corresponding equality conditions therefore give the denominator set $D_5(m)$ in every case.
Applying \cref{conj:2} with $d=5$ completes the proof.
\end{proof}

\section{Proof of \cref{cor:subcritical-hierarchy}}

In this section, we prove \cref{cor:subcritical-hierarchy}.
Let $d\ge 2$ and $2\le m<d$ be fixed integers and put
\[
 r=\lceil\log_m d\rceil,\qquad q=\lfloor m^r/d\rfloor,\qquad b=\lfloor(m-1)/q\rfloor.
\]
Observe that $r\ge2$, $m^{r-1}<d\le m^r<dm$, and $1\le q\le m-1$ holds, so $b\ge1$. Let $\pi_r(x)$ count the products of $r$ distinct primes up to $x$. Our proof follows the approach in \cref{sec:5}, replacing
the largest prime factor by the product of the $r$ largest
prime factors. Note that if
\[
    \frac{n}{t+1}<p_1\cdots p_r\le\frac nt,
\]
then $cp_1\cdots p_r\le n$ if and only if $c\in[t]$.

However, considering products of primes instead of primes introduces some additional technical difficulties. Whenever $r\ge 2$, two distinct products of $r$ primes may have some prime factors in common. Thus, we need to take into account the individual prime factors when defining admissibility. To this end, we introduce a multidimensional analogue of admissible families considered in \cref{sec:5}.

We first establish some basic properties of admissible arrays and show that it suffices to consider bounded coefficients. Then we obtain matching upper and lower bounds by considering a finite optimization problem involving admissible arrays, as in the proof of \cref{prop:weak-asymptotic}.

\subsection{Admissible arrays of coefficient sets}\label{subsec:admissible-arrays}

We introduce a generalization of \cref{def:admissible}. The labels in $[m]$ represent distinct primes within a coordinate, and $f_i$ specifies their classes in coordinate $i$.
\begin{definition}\label{def:as-adm}
Let $d,m\ge2$ and $r\ge1$. Let $J_1,\ldots,J_r$ be finite nonempty sets. An array $\mathcal C=(C_{\mathbf j})$, indexed by $\mathbf j\in J_1\times\cdots\times J_r$, of finite subsets of $\mathbb N$ is called $(d,m,r)$-admissible if there do not exist maps $f_i:[m]\to J_i$ (not necessarily injective) and sets
\[
 S_{\mathbf u}\subseteq C_{f_1(u_1),\ldots,f_r(u_r)}\qquad(\mathbf u\in[m]^r)
\]
satisfying
\begin{equation}\label{eq:as-adm}
 \begin{gathered}
 \sum_{\mathbf u}|S_{\mathbf u}|=dm,\qquad d\mid\sum_{\mathbf u:\,u_i=v}|S_{\mathbf u}|\quad(i\in[r],\ v\in[m]),\\
 \prod_{\mathbf u}\prod_{c\in S_{\mathbf u}}c\text{ is a perfect $d$th power}.
 \end{gathered}
\end{equation}
A coefficient set is called \textit{admissible} if the array consisting of this single entry is admissible.
\end{definition}

Note that the above definition is equivalent to \cref{def:admissible} when $r=1$. Indeed, since $d\mid |S_u|$ for every $u\in[m]$ and $\sum_{u=1}^m |S_u|=dm$, partitioning each $S_u$ into $d$-element subsets gives a total of $m$ such subsets. Unlike in the case when $r=1$ the arrangement of the coefficient sets may affect the admissibility of the array when $r\ge 2$. For instance, when $r=2$, the divisibility conditions in \eqref{eq:as-adm} require that $d$ divide every row and column sum of the matrix $(|S_{i,j}|)_{i,j\in[m]}$.

We use the following observation to bound the entry sizes and later the cofactors. A complete $m$-grid in $k$ coordinates splits into $m^{k-1}$ disjoint perfect matchings. Indeed, identifying $[m]$ with $\mathbb Z/m\mathbb Z$, the matchings are
\[
 \{(u,u+a_2,\ldots,u+a_k):u\in\mathbb Z/m\mathbb Z\}, \qquad (a_2,\ldots,a_k)\in(\mathbb Z/m\mathbb Z)^{k-1}.
\]
Each label in each coordinate occurs exactly once in a matching, and each cell belongs to exactly one matching.

\begin{lemma}\label{lem:as-cap}
Let $\mathcal C$ be a $(d,m,r)$-admissible array. Then every entry of $\mathcal C$ has size at most $b$. Moreover,
\begin{equation}\label{eq:as-num}
 bm^{r-1}<2d.
\end{equation}
\end{lemma}
\begin{proof}
Suppose that some entry $D$ contains at least $b+1$ elements. Since $q|D|\ge q(b+1)\ge m$, we can choose nonnegative integers $z_c\le q$, indexed by $c\in D$, such that $\sum_{c\in D}z_c=m$. Putting $e_c=dz_c$, we have
\[
 e_c\le dq\le m^r,\qquad d\mid e_c,\qquad \sum_{c\in D}e_c=dm.
\]

Using the partition of $[m]^r$ into perfect matchings described above, list the cells matched by the matching and repeat the list periodically. For each $c\in D$ in turn, assign $c$ to the next $e_c$ consecutive positions.

For each $\mathbf u\in[m]^r$, let $S_{\mathbf u}$ be the set of coefficients assigned to the cell $\mathbf u$. Since $e_c\le m^r$, no coefficient is assigned to the same cell twice. Hence
\[
 \sum_{\mathbf u\in[m]^r}|S_{\mathbf u}|=dm \qquad\text{and}\qquad \prod_{\mathbf u\in[m]^r}\prod_{c\in S_{\mathbf u}}c =\prod_{c\in D}c^{e_c},
\]
where the latter is a perfect $d$th power.

Moreover, the first $dm$ positions consist of exactly $d$ perfect matchings, possibly with repetitions. Thus, for every $i\in[r]$ and $v\in[m]$,
\[
 \sum_{\substack{\mathbf u\in[m]^r\\u_i=v}}|S_{\mathbf u}|=d.
\]
Taking all $f_i$ constant at the corresponding indices of $D$, we obtain a witness to \eqref{eq:as-adm}, contradicting admissibility.

Finally, since $m^r<(q+1)d$, $q\ge1$, and $bq\le m-1$, we have
\[
 bm^{r-1}<\frac{b(q+1)d}{m}\le\frac{2bqd}{m}<2d.\qedhere
\]
\end{proof}

The next lemma relates admissible arrays to sets of integers.

\begin{lemma}\label{lem:as-realization}
Let $K$ be a positive integer, let $J_1,\ldots,J_r$ be finite nonempty index sets, and let $V=(V_{i,j})_{i\in[r],\,j\in J_i}$ be a collection of pairwise disjoint nonempty finite sets of primes greater than $K$. Let $\mathcal C=(C_{\mathbf j})$ be an array of subsets of $[K]$. Define
\[
 A_{\mathcal C}(V):=\bigcup_{\mathbf j}\{cp_1\cdots p_r:c\in C_{\mathbf j},\ p_i\in V_{i,j_i}\ (i\in[r])\}.
\]
The representations of its elements are unique, and
\begin{equation}\label{eq:as-realization-count}
 |A_{\mathcal C}(V)|=\sum_{\mathbf j}|C_{\mathbf j}| \prod_{i=1}^r|V_{i,j_i}|.
\end{equation}
Moreover, the following hold:
\begin{enumerate}
\item[(i)] If $\mathcal C$ is admissible, then $A_{\mathcal C}(V)\in\Gamma_{dm,d}$.
\item[(ii)] If $|V_{i,j}|\ge m$ for every $i,j$ and $A_{\mathcal C}(V)\in\Gamma_{dm,d}$, then $\mathcal C$
is admissible.
\end{enumerate}
\end{lemma}

\begin{proof}
Since the displayed primes exceed $K$, they are uniquely determined as the $r$ largest prime factors of the represented integer. By the pairwise disjointness of the prime classes, they uniquely determine the ordered tuple $(p_1,\ldots,p_r)$, the index vector $\mathbf j$, and the coefficient $c$.
This proves \eqref{eq:as-realization-count}.

\emph{(i)} Suppose that $dm$ distinct elements of $A_{\mathcal C}(V)$ have a perfect $d$th-power product.
Since the prime classes are pairwise disjoint and the primes exceed all the coefficients, every displayed prime occurs a positive multiple of $d$ times in its coordinate. Therefore, there are at most $m$ distinct primes in each coordinate.
\emph{(i)} Suppose that there exists a set $B\subseteq A_{\mathcal C}(V)$
of size $dm$ such that $\prod_{a\in B}a$ is a perfect $d$th power.
Since the prime classes are pairwise disjoint and all the primes
in these classes exceed $K$, the product of the coefficients of
the elements of $B$ is a perfect $d$th power, and each prime
occurring in a given coordinate occurs a multiple of $d$ times.
In particular, there are at most $m$ distinct primes in each
coordinate.

For each $i\in[r]$, label the distinct primes occurring in the $i$th coordinate by distinct elements of $[m]$. Define $f_i:[m]\to J_i$ by setting $f_i(v)=j$ if the prime labelled $v$ in the $i$th coordinate belongs to $V_{i,j}$, and extend $f_i$ arbitrarily to the unused labels.

For each $\mathbf u\in[m]^r$, let $S_{\mathbf u}$ be the set of coefficients of those elements of $B$ whose prime in the $i$th coordinate is labelled $u_i$ for every $i\in[r]$. Then
\[
 S_{\mathbf u}\subseteq C_{f_1(u_1),\ldots,f_r(u_r)}
 \qquad\text{and}\qquad
 \sum_{\mathbf u\in[m]^r}|S_{\mathbf u}|=dm.
\]
Moreover, by the above observation, we have
\[
 d\mid\sum_{\mathbf u:\,u_i=v}|S_{\mathbf u}|
 \qquad(i\in[r],\ v\in[m]),
\]
and $\prod_{\mathbf u\in[m]^r}\prod_{c\in S_{\mathbf u}}c$ is a perfect $d$th power. This contradicts the admissibility of $\mathcal C$.

\emph{(ii)} Conversely, suppose that $\mathcal C$ is not admissible. Then there exist maps $f_i:[m]\to J_i$ and sets $S_{\mathbf u}\subseteq C_{f_1(u_1),\ldots,f_r(u_r)}$ satisfying \eqref{eq:as-adm}. Since $|V_{i,j}|\ge m$ for all $i$ and $j$, for each $i\in[r]$ we may choose distinct primes $q_{i,1},\ldots,q_{i,m}$ such that $q_{i,v}\in V_{i,f_i(v)}$ for every $v\in[m]$.

By the uniqueness of the representations, the integers
\[
 cq_{1,u_1}\cdots q_{r,u_r}
 \qquad(\mathbf u\in[m]^r,\ c\in S_{\mathbf u})
\]
are $dm$ distinct elements of $A_{\mathcal C}(V)$. Then their product is
\[
 \left(\prod_{\mathbf u\in[m]^r}\prod_{c\in S_{\mathbf u}}c\right)
 \prod_{i=1}^r\prod_{v=1}^m
 q_{i,v}^{\sum_{\mathbf u:\,u_i=v}|S_{\mathbf u}|},
\]
which is a perfect $d$th power by \eqref{eq:as-adm}. This contradicts $A_{\mathcal C}(V)\in\Gamma_{dm,d}$.
\end{proof}

\subsection{Preliminary estimates}

The next lemma extends \cref{lem:overlarge-fibers-negligible} to arrays by showing that sufficiently frequent arrays are admissible.

\begin{lemma}\label{lem:as-reduction}
Fix a positive integer $K$ and finite nonempty index sets $J_1,\ldots,J_r$. Let $V_{i,j}$ ($i\in[r]$, $j\in J_i$) be nonempty finite sets of primes greater than $K$, and pairwise disjoint. For each $\mathbf j=(j_1,\ldots,j_r)
\in J_1\times\cdots\times J_r$, fix a set $B_{\mathbf j}\subseteq[K]$.
Let $A\in\Gamma_{dm,d}$ be a set such that every element of $A$ can be written as $cp_1\cdots p_r$, where $p_1<\cdots<p_r$ and, for some $\mathbf j$, we have $c\in B_{\mathbf j}$ and $p_i\in V_{i,j_i}$ for all $i\in[r]$.

Let $s=\sum_{i=1}^{r}|J_i|$ and $N=\min_{i,j}|V_{i,j}|$. Then there exists an admissible array $\mathcal C=(C_{\mathbf j})$ with $C_{\mathbf j}\subseteq B_{\mathbf j}$ such that
\begin{equation}\label{eq:as-reduction}
    |A|\le\sum_{\mathbf j}|C_{\mathbf j}|\prod_{i=1}^r|V_{i,j_i}|+O\left(N^{-1/m^{s-1}}\sum_{\mathbf j}\prod_{i=1}^r|V_{i,j_i}|\right).
\end{equation}
The implied constants depend only on $d,m,K$ and $|J_1|,\ldots,|J_r|$.
\end{lemma}

\begin{proof}
Let $A_{\mathbf j}$ consist of the elements of $A$ of the form $cp_1\cdots p_r$, where $c\in B_{\mathbf j}$, $p_1<\cdots<p_r$, and $p_i\in V_{i,j_i}$ for each $i$. Since the displayed primes exceed $K$, the representations are unique. Thus the sets $A_{\mathbf j}$ partition $A$.

Set $\mathcal W=\prod_{i=1}^{r}\prod_{j\in J_i}V_{i,j}$. 
For $\mathbf w=(q_{i,j})_{i\in [r], j\in J_i}\in\mathcal W$, define
\[
 C_{\mathbf j}(\mathbf w)=\{c\in B_{\mathbf j}:cq_{1,j_1}\cdots q_{r,j_r}\in A\},
\]
where the entry is empty unless $q_{1,j_1}<\cdots<q_{r,j_r}$.
This defines the array $\mathcal C(\mathbf w)$.

As $\mathbf w$ ranges over $\mathcal W$, every tuple in $\prod_iV_{i,j_i}$ occurs exactly $|\mathcal W|/\prod_i|V_{i,j_i}|$ times as $(q_{i,j_i})_{i=1}^r$. Thus
\[
 \frac1{|\mathcal W|}\sum_{\mathbf w\in\mathcal W}|C_{\mathbf j}(\mathbf w)|=\frac{|A_{\mathbf j}|}{\prod_i|V_{i,j_i}|}.
\]
Define the weight of an array $\mathcal D=(D_{\mathbf j})$ by
\[
 w(\mathcal D)=\sum_{\mathbf j}|D_{\mathbf j}|\prod_i|V_{i,j_i}|.
\]
Summing over $\mathbf j$, we obtain
\begin{equation}\label{eq:as-array-average}
 \frac1{|\mathcal W|}\sum_{\mathbf w\in\mathcal W}w(\mathcal C(\mathbf w))=\sum_{\mathbf j}|A_{\mathbf j}|=|A|.
\end{equation}

Let $\mathcal{H}$ be the complete $s$-partite, $s$-uniform hypergraph with vertex classes given by $(V_{i,j})_{i\in [r], j\in J_i}$. For each array $\mathcal D=(D_{\mathbf j})$ with $D_{\mathbf j} \subseteq [K]$, form the subhypergraph $\mathcal{H}_{\mathcal{D}}$ with edges $\mathbf w$ satisfying $\mathcal C(\mathbf w)=\mathcal D$. Assume that the number of edges in $\mathcal{H}_{\mathcal{D}}$ exceeds $CN^{-1/m^{s-1}}|\mathcal W|$ for a sufficiently large constant $C=C(s,m)$. Then \cref{lem:unbalanced-complete-box} yields $m$-element sets
\[
 V'_{i,j}\subseteq V_{i,j} \quad (i\in [r], j\in J_i)
\]
such that $\mathcal C(\mathbf w)=\mathcal D$ on $\prod_{i\in [r],j\in J_i}V'_{i,j}$. In the notation of Lemma~\ref{lem:as-realization}, we have $A_{\mathcal D}(V')\subseteq A$. Thus $A_{\mathcal D}(V')\in\Gamma_{dm,d}$, and Lemma~\ref{lem:as-realization}(ii) shows that $\mathcal D$ is admissible.

Let $\mathcal W'$ consist of those $\mathbf w\in\mathcal W$ for which $\mathcal C(\mathbf w)$ is admissible. By the preceding argument, if $\mathcal D$ is non-admissible, then the number of edges in $\mathcal{H}_{\mathcal{D}}$ is at most $CN^{-1/m^{s-1}}|\mathcal W|$. Note that each non-admissible $\mathcal{C}(\mathbf w)$ corresponds to an edge of  $\mathcal{H}_{\mathcal{C}(\mathbf w)}$. Since there are at most $2^{K\prod_i|J_i|}$ possible arrays, it follows that the number of $\mathbf w\in \mathcal{W}$ such that $\mathcal{C}(\mathbf w)$ is non-admissible is $\ll N^{-1/m^{s-1}}|\mathcal W|$. Thus,
\[
 |\mathcal W'|=(1-O(N^{-1/m^{s-1}}))|\mathcal W|.
\]
Since
\[
 0\le w(\mathcal C(\mathbf w))\le K\sum_{\mathbf j}\prod_{i=1}^r|V_{i,j_i}|
\]
for every $\mathbf w\in\mathcal W$, it follows from \eqref{eq:as-array-average} that, for sufficiently large $N$,
\[
 \frac1{|\mathcal W'|}\sum_{\mathbf w\in\mathcal W'}w(\mathcal C(\mathbf w))=|A|+O\left(N^{-1/m^{s-1}}\sum_{\mathbf j}\prod_{i=1}^r|V_{i,j_i}|\right).
\]
Choose $\mathbf w_0\in\mathcal W'$ maximizing $w(\mathcal C(\mathbf w_0))$ and put $\mathcal C=\mathcal C(\mathbf w_0)$. Then
\[
 |A|\le w(\mathcal C)+O\left(N^{-1/m^{s-1}}\sum_{\mathbf j}\prod_{i=1}^r|V_{i,j_i}|\right),
\]
which proves \eqref{eq:as-reduction}.
For bounded $N$, the conclusion follows by taking $\mathcal C$ to be the empty array and enlarging the implied constant.
\end{proof}

Write $\mathbb P$ for the set of primes and $\Omega(a)$ for the number of prime factors of $a$, counted with multiplicity. We will use Landau's estimates
\begin{equation}\label{eq:as-landau}
 \begin{gathered}
 \pi_r(n)\sim\frac{n(\log\log n)^{r-1}}{(r-1)!\log n},\\
 \#\{a\le x:\Omega(a)=j\}\sim\frac{x(\log\log x)^{j-1}}{(j-1)!\log x}.
 \end{gathered}
\end{equation}
as $n,x\to\infty$, for fixed $j\ge1$. In particular, the corresponding upper bound for the latter count holds for $x\ge3$. Put $Y=(\log n)^{4m^r}$.

For $\Omega(a)\ge r$, write $a=c(a)P(a)$, where $P(a)=p_1(a)\cdots p_r(a)$ is the product of the $r$ largest prime factors of $a$, ordered nondecreasingly and counted with multiplicity. We call $c(a)$ the cofactor.

For dyadic $X=2^h$, $h\in\mathbb Z_{\ge0}$, write $N(X)=\#([X,2X)\cap\mathbb P)$. We will use
\begin{equation}\label{eq:as-dyadic-sum}
 \sum_{X_1\cdots X_j\le x}\prod_{i=1}^jN(X_i) \le j!\#\{a\le 2^jx:\Omega(a)=j\}.
\end{equation}
Indeed, each ordered prime tuple counted on the left belongs to a unique tuple of dyadic intervals, its product is at most $2^jx$, and each such product has at most $j!$ orderings of its prime factors.

\subsection{Pruning}

In this subsection, we show that, after discarding a small number of elements, we may assume that the cofactors in the canonical factorizations are bounded and that each prime product supports at most $b$ cofactors.

Throughout this subsection, the variables $X_i$ and $Z$ range over powers of two greater than or equal to $2$.
For a tuple $\mathbf X=(X_1,\ldots,X_s)$, write
\[
 X=\prod_{i=1}^sX_i,\qquad W(\mathbf X)=\prod_{i=1}^sN(X_i).
\]
Let $\Psi(x,y)$ denote the number of $y$-smooth positive integers up to $x$.

We first establish two estimates for summing over the dyadic boxes.

\begin{lemma}\label{lem:as-dyadic-estimates}
Fix an integer $r\ge2$ and a real number $0<\delta<1$.
As $n\to\infty$, we have
\[
 \sum_{\mathbf X:\,X\le n}X^{\delta-1}W(\mathbf X) \ll_{r,\delta}n^{\delta-1}\pi_r(n), \qquad 
 \sum_{\mathbf X:\,X\le n} \frac{\Psi(n/X,2X_1)}{N(X_1)^\delta}W(\mathbf X)\ll_{r,\delta}\frac{\pi_r(n)}{\log\log n},
\]
where both sums are over $r$-tuples $\mathbf X$.
\end{lemma}

\begin{proof}
For $s\ge1$, put
\[
 S_s(x)=\sum_{\mathbf X:\,X\le x}W(\mathbf X),
\]
where the sum is over $s$-tuples $\mathbf X$.
By \eqref{eq:as-dyadic-sum} and Landau's estimate,
\begin{equation}\label{eq:as-box-count}
 S_s(x)\ll_s \frac{x(\log\log(3x))^{s-1}}{\log(2x)} \qquad (x\ge1).
\end{equation}
The first estimate follows by partial summation.

For the second estimate, fixing $X_1=Z$ and summing first over the smooth integers counted by $\Psi(n/X,2Z)$,
we obtain
\[
 \begin{aligned}
 &\sum_{\mathbf X:\,X\le n}\frac{\Psi(n/X,2X_1)}{N(X_1)^\delta}W(\mathbf X) = \sum_Z N(Z)^{1-\delta}\sum_{\substack{c\le n/Z\\c\text{ is }2Z\text{-smooth}}} S_{r-1}(n/(cZ)).
 \end{aligned}
\]
Uniformly for $1\le u\le n$, estimate
\eqref{eq:as-box-count} gives
\[
 S_{r-1}(n/u)\ll_r\frac{n(\log\log n)^{r-2}}{u\log(2n/u)}\ll_r\frac{\pi_r(n)\log(2u)}{u\log\log n},
\]
where we used $\log n/\log(2n/u)\ll\log(2u)$.
Moreover, summing geometric series and applying Mertens' theorem and the prime number theorem, we have
\[
 \begin{aligned}
 \sum_{c\text{ is }2Z\text{-smooth}}\frac{\log(2cZ)}c &= \prod_{p\le2Z}(1-1/p)^{-1} \left(\log(2Z)+\sum_{p\le2Z}\frac{\log p}{p-1}\right)\ll(\log(2Z))^2.
 \end{aligned}
\]
Combining these estimates, we obtain
\[
 \begin{aligned}
 &\sum_{\mathbf X:\,X\le n}\frac{\Psi(n/X,2X_1)}{N(X_1)^\delta}W(\mathbf X)\ll_{r,\delta}\frac{\pi_r(n)}{\log\log n}
 \sum_Z\frac{N(Z)^{1-\delta}(\log(2Z))^2}{Z}\ll_{r,\delta}\frac{\pi_r(n)}{\log\log n},
 \end{aligned}
\]
since $N(Z)\ll Z/\log(2Z)$ and the dyadic series converges.
\end{proof}

We now use \cref{lem:unbalanced-complete-box} together with the preceding estimates to obtain the desired structural reduction.

\begin{lemma}\label{lem:as-tail}\label{prop:as-trunc}
For every fixed positive integer $K$, one can delete
\[
 O_{d,m}(K^{-1/m^r}\pi_r(n))+o(\pi_r(n))
\]
elements from any $A\subseteq[n]$ belonging to $\Gamma_{dm,d}$ so that every remaining element has a canonical factorization
\[
 a=c(a)P(a),\qquad c(a)\le K, \qquad P(a)=p_1\cdots p_r,\qquad Y<p_1<\cdots<p_r,
\]
where the $p_i$ are primes, and at most $b$ remaining elements have any given prime product $P(a)$.
The error is uniform in $A$ for fixed $K$.
\end{lemma}

\begin{proof}
By Landau's estimate, we may discard integers with fewer than $r$ prime factors at a cost of $o(\pi_r(n))$.

\emph{Bounding the cofactors.}
Put $\delta=1/m^r$, and let $A_K(\mathbf X)$ consist of the elements with $c(a)>K$ and
\[
 p_i(a)\in V_i=[X_i,2X_i)\cap\mathbb P \qquad \text{for }\ 1\le i\le r.
\]
If $A_K(\mathbf X)$ is nonempty, then $X\le n/K$ and $X_1\le\cdots\le X_r$. Moreover, every cofactor occurring
in $A_K(\mathbf X)$ is at most $n/X$ and is $2X_1$-smooth.

Consider the $(r+1)$-partite hypergraph whose edges are the canonical factorizations in $A_K(\mathbf X)$, with vertex
classes given by disjoint copies of the $2X_1$-smooth integers up to $n/X$ and the sets $V_1,\ldots,V_r$.
This hypergraph contains no complete $m$-grid. Otherwise, by the perfect-matching decomposition in \cref{subsec:admissible-arrays} and
the inequality $d\le m^r$, such a grid contains $d$ edge-disjoint perfect matchings whose union represents
$dm$ distinct elements of $A$ with product a perfect $d$th power, a contradiction.

Since $N(X_i)\gg N(X_1)$ for every $i$, \cref{lem:unbalanced-complete-box} gives
\begin{equation}\label{eq:as-dyadic}
 |A_K(\mathbf X)|\ll_{d,m}\left((n/X)^{1-\delta}+\frac{\Psi(n/X,2X_1)}{N(X_1)^\delta}\right)W(\mathbf X).
\end{equation}
Summing over the occupied boxes and applying Lemma~\ref{lem:as-dyadic-estimates}, we obtain
\[
 \begin{aligned}
 \#\{a\in A:c(a)>K\}&\ll_{d,m}n^{1-\delta}(n/K)^{\delta-1}\pi_r(n/K)+\frac{\pi_r(n)}{\log\log n}\\
 &\ll_{d,m}K^{-\delta}\pi_r(n)+o(\pi_r(n)),
 \end{aligned}
\]
where we used Landau's estimate and the fact that $K$ is fixed.
Thus, we may discard all elements with $c(a)>K$ at the claimed cost.

\emph{Restricting the prime products.}
By Landau's estimate and Mertens' theorem, the number of products of $r$ primes up to $n$ with a prime factor at
most $Y$ is at most
\[
 \sum_{p\le Y}\#\{v\le n/p:\Omega(v)=r-1\}\ll_r\frac{\pi_r(n)\log\log Y}{\log\log n}=o(\pi_r(n)),
\]
where we used $\log\log Y=o(\log\log n)$.
By \eqref{eq:as-landau}, the number of products with repeated prime factors is also $o(\pi_r(n))$.
Since each product supports at most $K$ remaining elements, we may discard another $o(\pi_r(n))$ elements and assume
that $Y<p_1(a)<\cdots<p_r(a)$.

It remains to bound the number of products supporting more than $b$ cofactors. Fix a dyadic box $\mathbf X$ and a
$(b+1)$-element subset $D$ of $[K]$.
Consider the $r$-partite hypergraph with vertex classes given by disjoint copies of $V_1,\ldots,V_r$, whose edges
are the increasing prime tuples $(p_1,\ldots,p_r)$ such that $cp_1\cdots p_r$ is a canonical factorization of a
remaining element for every $c\in D$.

This hypergraph contains no complete $m$-grid. Otherwise, the prime sets forming the grid must be pairwise disjoint,
since every tuple is increasing. As $Y>K$ for sufficiently large $n$, Lemma~\ref{lem:as-realization}(ii) would imply
that $D$ is admissible, contrary to Lemma~\ref{lem:as-cap}.

Since $N(X_i)\gg Y/\log Y$ in every occupied box, \cref{lem:unbalanced-complete-box} shows that this hypergraph has at most
\[
 O_{d,m}\left((Y/\log Y)^{-1/m^{r-1}}W(\mathbf X)\right)
\]
edges. Summing over all choices of $D$ and all boxes, and using estimate \eqref{eq:as-box-count}, we find that
the number of products supporting more than $b$ cofactors is at most
\[
  O_{d,m,K}\left((Y/\log Y)^{-1/m^{r-1}}\pi_r(n)\right)=o(\pi_r(n)).
\]
Deleting the corresponding elements costs only $o(\pi_r(n))$, since each product supports at most $K$ elements.

All estimates are uniform in $A$ for fixed $K$, completing the proof.
\end{proof}

For the lower bound, we leave gaps between the prime intervals to ensure that any forbidden selection must lie in one box. The following lemma shows why this works: the logarithmic vectors in a forbidden selection have nearly the same coordinates if they have nearly the same norm and their coordinates are sufficiently separated.

\begin{lemma}\label{lem:as-local}
Let $M\ge2$ and put $\Lambda=(2r)^{rm}$. Suppose that $dm$ distinct integers $cp_1\cdots p_r$, with $p_1<\cdots<p_r$ prime, have a perfect $d$th-power product. Suppose that all displayed primes exceed all coefficients, at most $b$ integers use each prime product, and each tuple satisfies
\[
 n/M<P=p_1\cdots p_r\le n,\quad \log p_1>2\log M,\quad \log p_{i+1}>\Lambda\log p_i \; \; \text{for }i<r.
\]
Then the primes appearing in different positions belong to disjoint sets. At each position at most $m$ distinct primes occur, and their ratio is at most $M$.
\end{lemma}

\begin{proof}
Let $A$ denote the set of the $dm$ selected integers.
For each $a\in A$, let $p_1(a)<\cdots<p_r(a)$ denote its displayed primes and set $\mathcal P(a):=\{p_1(a),\ldots,p_r(a)\}$.

Since the product of the elements of $A$ is a perfect $d$th power and all displayed primes exceed all coefficients, each displayed prime occurs at least $d$ times. Thus there are at most $rm$ distinct displayed primes.

Arrange these primes in increasing order and partition them into clusters $G_1,\ldots,G_g$, starting a new cluster whenever the logarithm of the next prime exceeds $2r$ times that of its predecessor.
Within each cluster, the ratio of the largest logarithm to the smallest is at most $(2r)^{rm-1}<\Lambda$.
Since $\log p_{i+1}>\Lambda\log p_i$ for each $i<r$, no two primes of the tuple can lie in the same cluster. Thus each tuple meets exactly $r$ clusters.

For each $i\in[g]$, let $s_i=|G_i|$ and let $n_i$ denote the number of elements $a\in A$ for which $\mathcal P(a)\cap G_i\ne\emptyset$.
Since each displayed prime occurs at least $d$ times and each prime tuple contains at most one prime from each cluster, we have
\begin{equation}\label{eq:as-clusters}
    ds_i\le n_i\le dm,\qquad s_i\le m,\qquad \sum_{i=1}^g s_i\le rm.
\end{equation}

We claim that any choice of one prime from each cluster contains at most one distinct prime tuple arising from the elements of $A$.
Indeed, suppose that two distinct prime tuples $\mathbf p$ and $\mathbf p'$ are contained in such a choice. Identifying these tuples with their sets of primes, let $p$ be the largest prime in their symmetric difference. Without loss of generality, assume that $p\in\mathbf p\setminus\mathbf p'$.
Every prime $p'\in\mathbf p'\setminus\mathbf p$ belongs to a different cluster from $p$ and satisfies $p'<p$. Then, by the definition of the clusters, $\log p'<\log p/(2r)$.
Thus, writing $P$ and $P'$ for the corresponding prime products, we obtain
\[
    \log P-\log P'=\sum_{\ell\in\mathbf p\setminus\mathbf p'}\log\ell-\sum_{\ell\in\mathbf p'\setminus\mathbf p}\log\ell>\log p-r\frac{\log p}{2r}=\frac{\log p}{2}>\log M.
\]
This contradicts the fact that both $P$ and $P'$ belong to $(n/M,n]$, proving the claim.

We now apply a double counting argument.
For each $a\in A$, let
\[
    J(a):=\{i\in[g]:\mathcal P(a)\cap G_i\ne\emptyset\}.
\]
Recall that $|J(a)|=r$ for every $a\in A$.
Consider the set
\[
    \mathcal I:=\left\{(a,q_1,\ldots,q_g)\in A\times G_1\times\cdots\times G_g:\mathcal P(a)\subseteq\{q_1,\ldots,q_g\}\right\}.
\]

First, fix an element $a\in A$.
For each $i\in J(a)$, the prime $q_i$ is uniquely determined by $\mathcal P(a)$, whereas for each $i\notin J(a)$, there are $s_i$ possible choices for $q_i$. Thus
\[
    |\mathcal I|=\sum_{a\in A}\prod_{i\notin J(a)}s_i.
\]
On the other hand, there are $\prod_{i=1}^g s_i$ ways to choose one prime from each cluster.
By the preceding claim, each such choice contains at most one distinct prime tuple arising from $A$.
Since at most $b$ elements of $A$ have the same prime tuple, we obtain
\[
    \sum_{a\in A}\prod_{i\notin J(a)}s_i=|\mathcal I|\le b\prod_{i=1}^g s_i.
\]

Dividing both sides by $\prod_{i=1}^g s_i$ and multiplying by $m^r$, we obtain
\begin{align*}
    bm^r&\ge\sum_{a\in A}\prod_{i\in J(a)}\frac{m}{s_i}\ge\sum_{a\in A}\left(1+\sum_{i\in J(a)}\left(\frac{m}{s_i}-1\right)\right)=dm+\sum_{i=1}^gn_i\left(\frac{m}{s_i}-1\right)\\
    &\ge dm+d\sum_{i=1}^g(m-s_i)\ge dm+d(gm-rm)=dm(1+g-r).
\end{align*}
The second inequality follows from $\prod_i(1+x_i)\ge1+\sum_i x_i$ for $x_i\ge0$, since $s_i\le m$. The remaining inequalities follow from \eqref{eq:as-clusters}.

By \eqref{eq:as-num}, we have $bm^r<2dm$.
It follows that $g<r+1$. Since every prime tuple meets exactly $r$ distinct clusters, we also have $g\ge r$. Thus $g=r$.

Since the clusters are ordered by increasing prime size, every prime tuple contains exactly one prime from each cluster, with $p_i(a)\in G_i$ for $a\in A,\ i\in[r]$.
In particular, the primes appearing in different positions belong to disjoint sets, and at most $m$ distinct primes occur in each position.

It remains to show that the ratio of any two primes in the same cluster is at most $M$.
Fix $i\in[r]$. For each $p\in G_i$, define its set of completions by
\[
    \mathcal T_i(p):=\left\{(p_j(a))_{j\ne i}:a\in A,\ p_i(a)=p\right\}.
\]
Since $p$ occurs in at least $d$ elements of $A$ and at most $b$ elements of $A$ have the same prime tuple, we have $|\mathcal T_i(p)|\ge\frac{d}{b}>\frac{m^{r-1}}{2},$ where the last inequality follows from \eqref{eq:as-num}.

Now let $p,p'\in G_i$ be distinct primes.
Both $\mathcal T_i(p)$ and $\mathcal T_i(p')$ are subsets of $\prod_{j\ne i}G_j$, whose cardinality is at most $\prod_{j\ne i}s_j\le m^{r-1}.$ Since $|\mathcal T_i(p)|+|\mathcal T_i(p')|>m^{r-1}$,
we have $\mathcal T_i(p)\cap\mathcal T_i(p')\ne\emptyset$. Choose a common completion $(q_j)_{j\ne i}$ and put $Q=\prod_{j\ne i}q_j$.
Without loss of generality, assume that $p<p'$.
Since both $pQ$ and $p'Q$ are prime products arising from elements of $A$, we have $n/M<pQ<p'Q\le n$.
Therefore,
\[
    \frac{p'}p=\frac{p'Q}{pQ}<\frac{n}{n/M}=M.
\]
This completes the proof.
\end{proof}

\subsection{Lower and upper bounds from admissible arrays}
We use the same index sets and coefficient restrictions in each prime box.

Fix a sufficiently large integer $M$; throughout this subsection $n\to\infty$ with $M,d,m$ fixed. Put
\[
 I_t(n)=\left(\frac n{t+1},\frac nt\right],\qquad N_t(n)=\pi_r(n/t)-\pi_r(n/(t+1))\quad(1\le t<M).
\]
Take
\[
 D=M^{M^3},\qquad L=M^3,\qquad R=MD^{r-1}.
\]
For both the lower and upper bounds, we use prime intervals separated by gaps of multiplicative ratio $M$.
Put
\[
    W=\exp(\log n/\log\log n), \qquad \Lambda=(2r)^{rm}.
\]

For each choice of $X_1,\ldots,X_{r-1}$ with $\log X_i\in\log(DM)\mathbb N$ satisfying
\begin{equation}\label{eq:as-boxes}
    Y<X_1<\cdots<X_{r-1}\le W/D,\qquad X_{i+1}>(DX_i)^\Lambda \quad(1\le i<r-1),
\end{equation}
put
\[
    X_r=\frac{n}{RX_1\cdots X_{r-1}}
\]
and define the corresponding \emph{prime box} by
\[
    B:=(X_1,DX_1]\times\cdots\times (X_{r-1},DX_{r-1}]\times(X_r,RX_r].
\]
Let $\mathcal B=\mathcal B(n)$ denote the collection of all such prime boxes.

By construction, $\prod_iX_i=n/R$. Since $X_i\le W/D$ for $i<r$ and $R=MD^{r-1}$, we have
\[
    X_r=\frac{n}{RX_1\cdots X_{r-1}}\ge\frac{n}{MW^{r-1}}>W^\Lambda
\]
for sufficiently large $n$.
Thus the prime intervals within each box are pairwise disjoint and arranged in increasing order.
In particular, every prime tuple $(p_1,\ldots,p_r)\in B$ satisfies
\[
    \log p_{i+1}>\Lambda\log p_i \qquad(1\le i<r).
\]

We now subdivide each prime box $B\in\mathcal B$ using the index sets
\[
 J_i=[L,DL-1]\cap\mathbb Z\quad(i<r),\qquad J_r=[L,RL-1]\cap\mathbb Z.
\]
For each $i\in[r]$ and $j\in J_i$, define
\[
    V_{i,j}(B):=\left(\frac{jX_i}{L},\frac{(j+1)X_i}{L}\right]\cap\mathbb P.
\]
The cell indexed by $\mathbf j=(j_1,\ldots,j_r)\in\prod_i J_i$ is $\prod_i V_{i,j_i}(B)$. We group cells according to the product ranges $I_t(n)$. Since $\prod_iX_i=n/R$, every prime tuple in this cell satisfies
\[
 \frac nR\prod_{i=1}^r\frac{j_i}{L}<p_1\cdots p_r\le\frac nR\prod_{i=1}^r\frac{j_i+1}{L}.
\]
For $1\le t<M$, let
\begin{equation}\label{eq:as-sets}
 E_t=\left\{\mathbf j\in J_1\times\cdots\times J_r:\prod_{i=1}^r\frac{j_i}{L}\ge\frac R{t+1},\quad
 \prod_{i=1}^r\frac{j_i+1}{L}\le\frac Rt\right\}.
\end{equation}
Thus $E_t$ indexes the cells whose corresponding real boxes lie entirely in the product range $I_t(n)$. These index sets are pairwise disjoint and independent of $B$.

Fix the first $r-1$ indices. The possible last indices satisfy
\[
 \frac{RL^r}{(t+1)\prod_{i<r}j_i}\le j_r\le \frac{RL^r}{t\prod_{i<r}(j_i+1)}-1.
\]
Denote the two fractions by $a_0,b_0$, respectively. Then $a_0\ge L$, $b_0\le RL$, and $b_0>a_0$ since $(1+1/L)^{r-1}<1+1/t$ for large $M$. The number of choices is $\max(0,\lfloor b_0\rfloor-\lceil a_0\rceil)$, which differs from $b_0-a_0$ by between $-2$ and $0$. Summing over the first $r-1$ indices gives
\[
 \frac{|E_t|}{RL^r}=\frac1t\left(\sum_{j=L}^{DL-1}\frac1{j+1}\right)^{r-1}-\frac1{t+1}\left(\sum_{j=L}^{DL-1}\frac1j\right)^{r-1}+O_r\left(\frac{D^{r-1}}{RL}\right).
\]
The first harmonic sum is at most $\log D$ and the second is at least $\log D$, with both equal to $\log D+O(1/L)$. Consequently,
\begin{equation}\label{eq:as-cellcount}
 0\le\frac1{t(t+1)}-\frac{|E_t|}{RL^r(\log D)^{r-1}} \ll_r\frac1{tL\log D}+\frac1{ML(\log D)^{r-1}}\ll_r M^{-4}.
\end{equation}
In particular, $E_t\ne\emptyset$ for $1\le t<M$ and sufficiently large $M$.

We consider arrays $\mathcal C=(C_{\mathbf j})$ satisfying the coefficient restrictions
\begin{equation}\label{eq:as-allowed}
 C_{\mathbf j}\subseteq[t]\quad(\mathbf j\in E_t),\qquad C_{\mathbf j}=\emptyset\quad\left(\mathbf j\notin\bigcup_{t=1}^{M-1}E_t\right).
\end{equation}
For such an array, define the average cardinality in the $t$th product range by
\begin{equation}\label{eq:as-profile}
 v_t(\mathcal C)=\frac1{|E_t|}\sum_{\mathbf j\in E_t}|C_{\mathbf j}|.
\end{equation}
If $\mathcal C$ is admissible, then $v_t(\mathcal C)\le\min(t,b)$ by \eqref{eq:as-allowed} and Lemma~\ref{lem:as-cap}. The next lemma explains why these ordinary averages appear in the counting formula.

For any array $\mathcal C=(C_{\mathbf j})$ satisfying \eqref{eq:as-allowed}, define
\[
 A_{\mathcal C}(n)=\bigcup_{B\in\mathcal B(n)} A_{\mathcal C}(V(B)), \qquad V(B)=(V_{i,j}(B))_{i,j},
\]
where $A_{\mathcal C}(V(B))$ is as in Lemma~\ref{lem:as-realization}.

\begin{lemma}\label{lem:as-counting}
For each prime box $B\in\mathcal B(n)$, put $\lambda_B=n/(RL^r\log n\prod_{i<r}\log X_i)$. Then
\begin{equation}\label{eq:as-populations}
 \prod_{i=1}^r|V_{i,j_i}(B)|=(1+o(1))\lambda_B,
\end{equation}
uniformly over the boxes and cells for fixed $M$, and $\min_{B,i,j}|V_{i,j}(B)|\to\infty$. Moreover,
\begin{equation}\label{eq:as-sum}
 \sum_{B\in\mathcal B(n)}\lambda_B\sim\frac{\pi_r(n)}{RL^r(\log(DM))^{r-1}}.
\end{equation}
For every array $\mathcal C$ satisfying \eqref{eq:as-allowed} with $|C_{\mathbf j}|\le b$, we have $A_{\mathcal C}(n)\subseteq[n]$ for sufficiently large $n$, and
\begin{equation}\label{eq:as-counting-weight}
 |A_{\mathcal C}(n)|=\left(\sum_{B\in\mathcal B(n)}\lambda_B\right)\left(\sum_{\mathbf j}|C_{\mathbf j}|\right)+o(\pi_r(n)).
\end{equation}
More precisely, in terms of the average cardinalities,
\begin{equation}\label{eq:as-size}
 |A_{\mathcal C}(n)|=\sum_{t=1}^{M-1}v_t(\mathcal C)N_t(n)+O_{d,m}(M^{-3}\pi_r(n))+o(\pi_r(n)).
\end{equation}
All $o$-terms are uniform over these arrays for fixed $M$. 
\end{lemma}

\begin{proof}
For fixed $M$, the prime number theorem gives
\[
 |V_{i,j}(B)|=\pi\left(\frac{(j+1)X_i}{L}\right)-\pi\left(\frac{jX_i}{L}\right)=(1+o(1))\frac{X_i}{L\log X_i},
\]
uniformly over the boxes and indices. Indeed, the endpoints are fixed positive multiples of $X_i$, and $\min_i X_i\to\infty$ uniformly over the boxes. In particular, every prime class is nonempty for sufficiently large $n$, and the smallest class size tends to infinity. Since $X_i\le W/D$ for $i<r$, we have $\log X_r=\log n-\log R-\sum_{i<r}\log X_i\sim\log n$. Multiplying the prime counts and using $\prod_iX_i=n/R$ proves \eqref{eq:as-populations}.

We next estimate $\sum_{B\in\mathcal B}\lambda_B$. Put
\[
 S=\sum_{\substack{s\in \log(DM)\mathbb N\\\log Y<s\le\log(W/D)}}\frac1s
 \sim\frac{\log\log n}{\log(DM)},
\]
by the harmonic-sum estimate. 
Writing $s_i=\log X_i$, the separation condition becomes $s_{i+1}>\Lambda(s_i+\log D)$. By a standard argument, we have
\[\sum_{\substack{s_i\in \log(DM)\mathbb N\\\log Y<s_i\le\log(W/D)\\s_{i+1}>\Lambda(s_i+\log D)}}\frac1{s_1s_2\cdots s_{r-1}} \sim \frac1{(r-1)!}\sum_{\substack{s_i\in \log(DM)\mathbb N\\\log Y<s_i\le\log(W/D)}}\frac1{s_1s_2\cdots s_{r-1}} \sim \frac{S^{r-1}}{(r-1)!}.\]
Indeed, for $r\ge3$, tuples containing two coordinates with values $s\le s'\le\Lambda(s+\log D)$ have total weight $O_{d,m,M}(S^{r-2})$, since the sum of $1/s'$ over this range is uniformly bounded for each $s$. Every remaining tuple has exactly one permutation in increasing order, and that permutation satisfies the separation condition. For $r=2$, all three expressions equal $S$.
It follows that
\[
 \sum_{B\in\mathcal B}\frac1{\prod_{i<r}\log X_i}=\frac{S^{r-1}}{(r-1)!}+O_{d,m,M}(S^{r-2}).
\]
Thus, by Landau's formula \eqref{eq:as-landau},
\[
 \sum_{B\in\mathcal B}\lambda_B=\frac{n}{RL^r\log n}\sum_{B\in\mathcal B}\frac1{\prod_{i<r}\log X_i} \sim\frac{\pi_r(n)}{RL^r(\log(DM))^{r-1}},
\]
which proves \eqref{eq:as-sum}.

It remains to estimate $|A_{\mathcal C}(n)|$. Every prime tuple in a box is increasing and its primes exceed $M$ for sufficiently large $n$. Thus, the local representations are unique by Lemma~\ref{lem:as-realization}. The intervals $(X_i,DX_i]$ corresponding to distinct choices of $X_i$ are disjoint. Thus the first $r-1$ primes uniquely determine the box, and the sets $A_{\mathcal C}(V(B))$ are disjoint over $B\in \mathcal{B}$.

If $\mathbf j\in E_t$, then $p_1\cdots p_r\in I_t(n)$ and $c\in C_{\mathbf j}\subseteq[t]$, so $cp_1\cdots p_r\le n$. This proves the inclusion in $[n]$. By \eqref{eq:as-realization-count},
\begin{equation}\label{eq:as-construction-count}
 |A_{\mathcal C}(n)|=\sum_{B\in\mathcal B}\sum_{\mathbf j}|C_{\mathbf j}|\prod_i|V_{i,j_i}(B)|.
\end{equation}
Combining \eqref{eq:as-construction-count} with \eqref{eq:as-populations} and \eqref{eq:as-sum} proves \eqref{eq:as-counting-weight}. Since $\sum_{\mathbf j}|C_{\mathbf j}|=\sum_{t=1}^{M-1}|E_t|v_t(\mathcal C)$ by \eqref{eq:as-allowed} and \eqref{eq:as-profile}, we obtain
\[
 |A_{\mathcal C}(n)|=\left(\frac{\log D}{\log(DM)}\right)^{r-1}\pi_r(n)\sum_{t=1}^{M-1}\frac{|E_t|v_t(\mathcal C)}{RL^r(\log D)^{r-1}}+o(\pi_r(n)).
\]
By \eqref{eq:as-cellcount} and the bound $v_t(\mathcal C)\le b$ for $1\leq t\leq M-1$, we have
\[
 \sum_{t=1}^{M-1}\frac{|E_t|v_t(\mathcal C)}{RL^r(\log D)^{r-1}}=\sum_{t=1}^{M-1}\frac{v_t(\mathcal C)}{t(t+1)}\ +O_{d,m}(M^{-3}).
\]
Since $D=M^{M^3}$, we have
\[
 \left(\frac{\log D}{\log(DM)}\right)^{r-1}=\left(\frac{M^3}{M^3+1}\right)^{r-1}=1+O_{d,m}(M^{-3}).
\]
Using $\sum_{t=1}^{M-1}v_t(\mathcal C)/(t(t+1))\le b$ and Landau's formula $N_t(n)=\pi_r(n)/(t(t+1))+o(\pi_r(n))$ for each fixed $t$, we obtain \eqref{eq:as-size}. 
\end{proof}

The following is the analogue of \cref{lem:lower-schedule-construction}.

\begin{lemma}\label{lem:as-construction}
Let $\mathcal C$ be an admissible array satisfying \eqref{eq:as-allowed}. Then, for sufficiently large $n$,
\[
 A_{\mathcal C}(n)\in\Gamma_{dm,d},
\]
and its cardinality is given by \eqref{eq:as-size}.
\end{lemma}
\begin{proof}
By Lemmas~\ref{lem:as-cap} and~\ref{lem:as-counting}, the counting formula holds. Each prime product determines its increasing prime tuple, hence its box and cell, so at most $b$ constructed integers have that product.

Suppose that $dm$ distinct elements of $A_{\mathcal C}(n)$ have a perfect $d$th-power product. Since the retained prime products lie in the intervals $I_t(n)$, they satisfy $n/M<p_1\cdots p_r\le n$. The prime boxes ensure $\log p_1>2\log M$ for sufficiently large $n$ and $\log p_{i+1}>\Lambda\log p_i$ for every $i<r$. Thus Lemma~\ref{lem:as-local} applies, and any two primes in the same position have ratio at most $M$.

We claim that all the selected integers must belong to a single prime box. Indeed, for $i<r$, if two primes $p_i,p_i'$ in position $i$ belong to different intervals $(X_i,DX_i]$ and $(X_i',DX_i']$, with $X_i<X_i'$, then $X_i'\ge DMX_i$ since $\log X_i,\log X_i'\in\log(DM)\mathbb N$. Consequently,
\[
 \frac{p_i'}{p_i}>\frac{X_i'}{DX_i}\ge M,
\]
a contradiction. Hence the smaller primes of all selected integers belong to the same respective intervals, which determine a single box $B$.

Within $B$, all prime classes are disjoint, including across different coordinates. By Lemma~\ref{lem:as-realization}(i), the set $A_{\mathcal C}(V(B))$ belongs to $\Gamma_{dm,d}$, so it cannot contain the selected integers. This contradiction proves the lemma.
\end{proof}

We now establish the analogue of \cref{lem:overlarge-fibers-negligible}. 

\begin{lemma}\label{lem:as-upper}
For every $A\subseteq[n]$ belonging to $\Gamma_{dm,d}$, there exists an admissible array $\mathcal D$ satisfying
\eqref{eq:as-allowed} such that
\begin{equation}\label{eq:as-upper-lemma}
        |A|\le{}\sum_{t=1}^{M-1}v_t(\mathcal D)N_t(n)+b\pi_r(n/M)+O_{d,m}\left(\frac{\pi_r(n)}{M^3}\right)+o(\pi_r(n)).
\end{equation}
The $o$-term is uniform in $A$ for fixed $M$.
\end{lemma}

\begin{proof}
Take $K=M^{3m^r}$, and apply \cref{lem:as-tail} to obtain $A'\subseteq A$ with
\[
 |A\setminus A'|=O_{d,m}(M^{-3}\pi_r(n))+o(\pi_r(n)).
\]
Each element of $A'$ has a canonical factorization $a=c(a)P(a)$ with $c(a)\le K$ and $P(a)$ a product of $r$ distinct primes greater than $Y$, and at most $b$ elements of $A'$ have any given prime product.

Let $\mathcal C_0$ denote the array with $C_{\mathbf j}^{(0)}=\{1\}$ on every allowed cell ($\mathbf j\in\bigcup_{t<M}E_t$) and empty entries elsewhere. This array is admissible since every entry has at most one element and $m^r<dm$.

The set $A_{\mathcal C_0}(n)$ consists precisely of the prime products retained in the subdivision. Since at most $b$ elements have any given prime product, the elements of $A'$ with products outside the retained cells number at most
\[
 b\bigl(\pi_r(n)-|A_{\mathcal C_0}(n)|\bigr).
\]

Choose an admissible array $\mathcal D$ satisfying \eqref{eq:as-allowed} that maximizes $\sum_{\mathbf j}|D_{\mathbf j}|$. For each box $B\in\mathcal B(n)$, let $A_B$ consist of the elements of $A'$ whose prime tuples belong to the retained cells of $B$. If $a\in A_B$ has its prime tuple in a cell indexed by $\mathbf j\in E_t$, then $P(a)>n/(t+1)$, so $c(a)\le n/P(a)<t+1$. Since $c(a)$ is an integer, $c(a)\in[t]$. Thus the coefficient restrictions in \eqref{eq:as-allowed} hold.

Applying Lemma~\ref{lem:as-reduction} to $A_B$ with coefficient bound $M$, we obtain an admissible array $\mathcal C^{(B)}$ satisfying \eqref{eq:as-allowed}. By \eqref{eq:as-populations} and the fact that the index sets are fixed, we have
\[
\sum_{\mathbf j}\prod_{i=1}^r|V_{i,j_i}(B)|=O_{d,m,M}(\lambda_B).
\]
Since the smallest prime class tends uniformly to infinity, the error term in \eqref{eq:as-reduction} is $o(\lambda_B)$. Again by \eqref{eq:as-populations}, and using the maximality of $\mathcal D$, we obtain
\[
 |A_B|\le\lambda_B\left(\sum_{\mathbf j}|C_{\mathbf j}^{(B)}|+o(1)\right)\le\lambda_B\left(\sum_{\mathbf j}|D_{\mathbf j}|+o(1)\right),
\]
uniformly in $A$ and over the boxes. The sets $A_B$ are pairwise disjoint. Summing over the boxes and using \eqref{eq:as-sum} and \eqref{eq:as-counting-weight} gives
\[
 \sum_{B\in\mathcal B}|A_B|\le\left(\sum_{B\in\mathcal B}\lambda_B\right)\left(\sum_{\mathbf j}|D_{\mathbf j}|\right)+o(\pi_r(n))=|A_{\mathcal D}(n)|+o(\pi_r(n)).
\]
Combining the deletion, the omitted prime products, and the retained cells, we obtain
\begin{align*}
 |A|\le{}&|A\setminus A'|+b\bigl(\pi_r(n)-|A_{\mathcal C_0}(n)|\bigr)+|A_{\mathcal D}(n)|+o(\pi_r(n)).
\end{align*}
The counting formula \eqref{eq:as-size} gives
\begin{align*}
 |A_{\mathcal C_0}(n)|&=\pi_r(n)-\pi_r(n/M)+O_{d,m}(M^{-3}\pi_r(n))+o(\pi_r(n)),\\
 |A_{\mathcal D}(n)| &=\sum_{t=1}^{M-1}v_t(\mathcal D)N_t(n)+O_{d,m}(M^{-3}\pi_r(n))+o(\pi_r(n)),
\end{align*}
where the first equality uses $v_t(\mathcal C_0)=1$ and telescoping. Substituting these estimates gives \eqref{eq:as-upper-lemma}. All $o$-terms are uniform in $A$ for fixed $M$, since $K$ is fixed in terms of $d,m,M$.
\end{proof}

\subsection{Convergence of $F_{dm,d}(n)/\pi_r(n)$ and applications}
As in \cref{prop:weak-asymptotic}, define the finite maximum
\begin{equation}\label{eq:as-alphaM}
 \alpha_M:=\max_{\mathcal C}\left(\sum_{t=1}^{M-1}v_t(\mathcal C)\left(\frac1t-\frac1{t+1}\right)+\frac bM\right),
\end{equation}
where the maximum is taken over all $(d,m,r)$-admissible arrays satisfying \eqref{eq:as-allowed}. This optimization is independent of $n$; the term $b/M$ accounts for the tail in Lemma~\ref{lem:as-upper}.

If we extend the finite maximum to $m\ge d$ (so $r=1$), it reduces to that in \cref{sec:5}. Indeed, each $E_t$ is nonempty: after scaling by $1/M$, its cells are subintervals of length $1/(ML)$ in $(1/(t+1),1/t]$. Choose a largest entry $D_t$ in each $E_t$. Then $D_t\subseteq[t]$, the resulting family is admissible, and $|D_t|\ge v_t(\mathcal C)$. Conversely, repeating each $D_t$ of an admissible family on $E_t$ gives equality. Since $b=\lfloor(m-1)/q\rfloor=\lceil m/q\rceil-1=J(m,d)-1$ for $q=\lfloor m/d\rfloor$, \eqref{eq:as-alphaM} reduces exactly to the maximum in \cref{prop:weak-asymptotic}:
\[
 \max_{\mathcal D}\left(\sum_{t=1}^{M-1}|D_t|\left(\frac1t-\frac1{t+1}\right)+\frac{J(m,d)-1}{M}\right).
\]

The singleton array $\mathcal C_0$ has $v_t(\mathcal C_0)=1$ for every $t$, so
\begin{equation}\label{eq:as-bd}
 1-1/M+b/M\le\alpha_M\le b.
\end{equation}

We now prove the multidimensional analogue of \cref{prop:weak-asymptotic}.
\begin{proposition}\label{prop:as-limit}
For every sufficiently large integer $M$, we have
\begin{equation}\label{eq:as-alpha}
 \begin{aligned}
 \alpha_M-\frac bM-O_{d,m}(M^{-3})&\le\liminf_{n\to\infty}\frac{F_{dm,d}(n)}{\pi_r(n)}\\
 &\le\limsup_{n\to\infty}\frac{F_{dm,d}(n)}{\pi_r(n)}\le\alpha_M+O_{d,m}(M^{-3}).
 \end{aligned}
\end{equation}
In particular, $\alpha_{d,m}:=\lim_{n\to\infty}F_{dm,d}(n)/\pi_r(n)$ exists and equals $\lim_{M\to\infty}\alpha_M$.
\end{proposition}
\begin{proof}
Fix $M$, and choose an admissible array $\mathcal C$ attaining the maximum in \eqref{eq:as-alphaM}. 
By Lemma~\ref{lem:as-construction}, we have
\[
 F_{dm,d}(n)\ge\sum_{t=1}^{M-1}v_t(\mathcal C)N_t(n)-O_{d,m}(M^{-3}\pi_r(n))-o(\pi_r(n)).
\]
Since $N_t(n)/\pi_r(n)\to1/(t(t+1))$ for each $1\le t<M$, this gives
\begin{equation}\label{eq:as-lower}
 \frac{F_{dm,d}(n)}{\pi_r(n)}\ge\alpha_M-\frac bM-O_{d,m}(M^{-3})-o(1).
\end{equation}
On the other hand, apply Lemma~\ref{lem:as-upper} to an extremal set $A\subseteq[n]$, divide by $\pi_r(n)$, and use Landau's formula and the definition of $\alpha_M$. This gives
\begin{equation}\label{eq:as-upper}
 \frac{F_{dm,d}(n)}{\pi_r(n)}\le\alpha_M+O_{d,m}(M^{-3})+o(1).
\end{equation}
All $o$-terms tend to zero as $n\to\infty$ with $M$ fixed. Taking lower and upper limits gives \eqref{eq:as-alpha}. By \eqref{eq:as-bd} these limits are finite, and their difference is at most $b/M+O_{d,m}(M^{-3})$. Letting $M\to\infty$ shows that they agree. Calling the common limit $\alpha_{d,m}$, we deduce from \eqref{eq:as-alpha} that $|\alpha_{d,m}-\alpha_M|\le b/M+O_{d,m}(M^{-3})$, which proves the last assertion.
\end{proof}

\begin{proof}[Proof of \cref{cor:subcritical-hierarchy}]
By \eqref{eq:as-bd} and Proposition~\ref{prop:as-limit}, $1\le\alpha_{d,m}\le b$. More precisely, since $v_t(\mathcal C)\le\min(t,b)$ for admissible arrays, for $M>b$ we have
\[
 \alpha_M\le\sum_{t=1}^{M-1}\frac{\min(t,b)}{t(t+1)}+\frac bM=\sum_{j=1}^b\frac1j.
\]
Letting $M\to\infty$ gives $\alpha_{d,m}\le\sum_{j=1}^b1/j$. By Landau's formula,
\[
 F_{dm,d}(n)=(C_{d,m}+o(1))\frac{n(\log\log n)^{\lceil\log_m d\rceil-1}}{\log n}, \qquad C_{d,m}=\frac{\alpha_{d,m}}{(r-1)!}>0.
\]
Finally, for any fixed $\varepsilon>0$, choose $M$ sufficiently large and take an array $\mathcal C$ attaining the maximum in \eqref{eq:as-alphaM}. Lemma~\ref{lem:as-construction} and the estimate used in \eqref{eq:as-lower} show that $|A_{\mathcal C}(n)|\ge(\alpha_{d,m}-\varepsilon)\pi_r(n)$ for all sufficiently large $n$.
\end{proof}

\appendix
\section{Verification of \cref{lem:explicit-coefficient-data}}\label{app:explicit-finite-checks}

\subsection{A test for admissibility}
Let $\mathcal F$ be a family in \cref{lem:explicit-coefficient-data}, and let $P$ be the set of primes dividing its coefficients. For a $d$-element subset $S$ of a member of $\mathcal F$, put
\[
    \nu_d(S)=\left(\sum_{c\in S}v_p(c)\bmod d\right)_{p\in P}, \qquad V=\left\{\nu_d(S): S\in\binom{B}{d},\ B\in\mathcal F\right\}.
\]
In $(\mathbb Z/d\mathbb Z)^P$, form the sets 
\begin{equation}\label{eq:explicit-finite-recursion} 
R_0=\{0\},\qquad R_{j+1}=R_j+V\quad(0\le j<m).
\end{equation}
By induction, $R_j$ contains exactly the valuation vectors of products obtained from $j$ allowed subsets, with repetition. Thus $\mathcal F$ is $(d,m)$-admissible if and only if $0\notin R_m$.

For example, take $K=\{1,2,3,5,7\}$ in the row for $d=4$ and $m\in\{6,11\}$ of \cref{tab:explicit-lower-data}. Each four-element subset omits one coefficient. For the product to be a fourth power, each of $2,3,5,7$ must be omitted at least $m\bmod 4$ times. This requires at least eight omissions when $m=6$ and twelve when $m=11$, although only $m$ omissions are available.

Applying \eqref{eq:explicit-finite-recursion} to the ten exceptional cases of \cref{tab:explicit-lower-data} gives $0\notin R_m$ in every case.
For each case, the table records the numbers of allowed valuation vectors and of vectors reachable after $m$ choices.
\[
\setlength{\arraycolsep}{3pt}
\begin{array}{c|r|rrr|rrrrrr}
d & 3 & 4&4&4 & 5&5&5&5&5&5\\
m & 5 & 6&7&11 & 7&8&9&13&14&19\\ \hline
|V|   &4 &5&20&5 &7&27&77&7&7&7\\
|R_m| &26 &150&4\,086&255 &440&252\,316&1\,945\,893&10\,374&3\,082&15\,415
\end{array}
\]
For each row of \cref{tab:explicit-upper-data} with a fixed cutoff $T$, take every $B\in\binom{[T]}b$ and apply the same test to $\{B\}$, adjoining $[d]$ when indicated. Counting each value of $m$ separately gives $4\,143$ cases, all with $0\in R_m$.
The remaining row of \cref{tab:explicit-upper-data} has $(d,m,b)=(3,5,5)$ and applies to every $T\ge5$.
In this case $J=5$, so \cref{lem:admissible-size} shows that no $(3,5)$-admissible family can contain a five-element set.

\subsection{The mixed fifth-power tests}\label{app:explicit-mixed-checks}
For \cref{tab:explicit-upper-mixed-data}, write the family as $\mathcal H\cup\{C\}$, where $C$ is the last set in its row. 
Throughout this subsection, let $P$ be the set of primes dividing the coefficients of $\mathcal H\cup\{C\}$. We write $R_j(\mathcal H)$ for the set obtained from \eqref{eq:explicit-finite-recursion} using $\mathcal H$, with all valuation vectors indexed by this same set $P$.
The two rows consisting of $[6]$ alone are covered directly by \eqref{eq:explicit-finite-recursion}. For the remaining rows, suppose that $r$ of the $m$ subsets are chosen from $C$ and that the other $m-r$ subsets contribute $w\in R_{m-r}(\mathcal H)$. For each $c\in C$, form the column $u_c=(1,(v_p(c)\bmod 5)_{p\in P})$ over $\mathbb F_5$, using the primes of the whole family. These choices can be completed to a fifth-power product precisely when there are integers $a_c$ satisfying
\begin{equation}\label{eq:explicit-incidence-lift}
   0\le a_c\le r,\qquad \sum_{c\in C}a_c=5r,\qquad \sum_{c\in C}a_c u_c=(0,-w)\quad\text{in }\mathbb F_5^{1+|P|}.
\end{equation}
Indeed, $a_c$ counts occurrences of $c$ in the $r$ subsets.
Conversely, for $r>0$ there are at least five positive counts and at most five equal to $r$. Choose five positive counts including all those equal to $r$, and subtract one from each. The remaining counts are at most $r-1$ and sum to $5(r-1)$. Induction realizes the counts by $r$ five-element subsets.

For any solution of the linear system over $\mathbb F_5$, let $\rho_c\in\{0,1,2,3,4\}$ be its representatives. It lifts to a solution of \eqref{eq:explicit-incidence-lift} if and only if $\rho_c\le r$ for each $c$ and
\[
   \sum_c\rho_c\le 5r\le \sum_c\left(\rho_c+5\left\lfloor \frac{r-\rho_c}{5}\right\rfloor\right).
\]
Indeed, the first coordinate gives $\sum_c\rho_c\equiv0\pmod5$, and increasing individual counts by five gives every multiple of five between the two endpoints.

If $0\in R_m(\mathcal H)$, the initial family already supplies the required product. For each $C$ with dependent columns, row reduction gives a nonzero vector in the kernel of the column matrix. In every such case one of its four nonzero multiples passes the lift test with $r=m$ and $w=0$, so $C$ alone supplies the required product. This also covers the single seven-element sets in $[12]$ and eight-element sets in $[16]$, since their augmented columns have at most six and seven coordinates, respectively, after zero coordinates are discarded. For independent columns, the linear system has at most one solution for each $(r,w)$. Testing $1\le r<m$ suffices for the remaining pairs. At $r=m$ each $a_c$ would be a multiple of five and at most $m<10$, while $|C|<m$.

The table lists the six mixed rows in their order of appearance.
The second column counts admissible initial choices $\mathcal H$, and the third counts final sets $C$ with independent columns.
Each pair counted in the last column passes the lift test.
\[
\begin{array}{c|r|r|r}
m & \text{initial choices} & \text{final choices} & \text{pairs}\\ \hline
8 & 2 & 3\,922 & 7\,844\\
8 & 9 & 272 & 2\,448\\
9 & 1 & 965 & 965\\
9 & 3 & 23\,750 & 71\,250\\
9 & 14 & 695 & 9\,730\\
9 & 17 & 695 & 11\,815\\ \hline
  & & &104\,052
\end{array}
\]
The accompanying program \texttt{verify\_coefficients.cpp} reproduces the finite checks from the three coefficient tables. Compile and run it with
\begin{verbatim}
c++ -std=c++17 -O2 verify_coefficients.cpp -o verify_coefficients
./verify_coefficients
\end{verbatim}

\section*{Acknowledgments}
J. Chae and C.H. Yip thank Institute for Basic Science for hospitality during their visit in December 2025 and December 2026, where most work of this project was done. J. Chae was supported by the Samsung STF grant SSTF-BA2201-02 and by the National Research Foundation of Korea(NRF) grants funded by the Korea government(MSIT), NRF-2022R1C1C1010300 and RS-2026-25607520. S. Yoo was supported by the Institute for Basic Science (IBS-R029-C1). 

The authors also acknowledge the use of GPT to assist with the writing of the manuscript, as well as for checking some calculations in the examples. 

\bibliographystyle{abbrv}
\bibliography{references}

\end{document}